\documentclass[aos,preprint]{imsart}
\RequirePackage{amsthm,amsmath,amsfonts,amssymb}
\RequirePackage[numbers]{natbib}
\RequirePackage[hidelinks]{hyperref}
\startlocaldefs
\theoremstyle{plain}
\newtheorem{theorem}{Theorem}
\newtheorem{proposition}{Proposition}
\newtheorem{corollary}{Corollary}
\newtheorem{lemma}{Lemma}
\theoremstyle{definition}

\newtheorem{remark}{Remark}
\newcommand{\ind}{\mathbb{I}}

\newcommand{\tr}{\operatorname{tr}}
\newcommand{\TV}{\operatorname{TV}}

\newcounter{packing}
\renewcommand{\thepacking}{\Alph{packing}}
\endlocaldefs
\begin{document}
\begin{frontmatter}
\pdfsubject{Statistics Theory}
\title{Adaptive minimax detection of heterogeneous Gaussian blocks}
\runtitle{Adaptive Gaussian block detection}
\begin{aug}
\author[A]{\fnms{Zhiru}~\snm{Zheng}\ead[label=e1]{allen1ever@sjtu.edu.cn}}
\author[B]{\fnms{Yangdi}~\snm{Wang}}
\address[A]{School of Physics and Astronomy, Shanghai Jiao Tong University\printead[presep={,\ }]{e1}}
\address[B]{School of Business and Management, Shanghai International Studies University}
\end{aug}
\runauthor{Z. Zheng and Y. Wang}
\begin{abstract}
How strong must a collection of Gaussian blocks be for a test to detect it without knowing the number, shapes or strengths of the blocks? For fixed-order arrays and uniform hypergraphs with known unit noise variance, we give a single test and a rate equation based on pairwise overlaps. The test applies to globally nonnegative signals with prescribed block masses and to signed signals with prescribed block energies. Under packing conditions the rate matches the minimax lower bound up to constants at fixed error. The construction is information-theoretic. A common linear functional on moment tensors controls mixtures over profiles, and a Gaussian comparison at half amplitude also yields the detection radius for arbitrary sets of fixed shift directions up to constants. Given a menu of shapes and a bound on the count, we determine the minimax risk to additive $o(1)$ in a critical window. For positive squares the product formula permits subpolynomial counts but can fail for polynomial counts. Gaussian logarithmic Sobolev deficits quantify the slack in the comparison through the change in risk under attenuation.
\end{abstract}

\end{frontmatter}
\section{Introduction}\label{sec:1}

Several weak submatrices in a noisy array may together reveal a signal that is undetectable in any one of them. To exploit this effect we must combine evidence across blocks whose number, shapes and strengths may all be unknown. The same problem arises in tensors and weighted hypergraphs.

Consider first a single rectangle in an $n_1\times n_2$ matrix of independent Gaussian entries with unit variance. All means vanish under the null. Under the alternative, some $k_1$ rows and $k_2$ columns form a rectangle with means at least $\mu>0$ and the remaining means vanish. How strong must the signal be if neither side length is known?

\textbf{One test for every rectangle.}
Fix an upper bound $\epsilon\in(0,1/2)$ on the sum of the false alarm probability and the worst miss probability. To describe the threshold, draw two independent uniform $k_j$-subsets of $[n_j]$ on each axis $j=1,2$, independently across axes. If $X_j$ counts their common labels, the rectangles share $X_1X_2$ entries. Let $s_*>0$ solve
\begin{equation}\label{eq:1}
 E\exp(s_*X_1X_2)=2 .
\end{equation}
One test given only $n_1,n_2$ and $\epsilon$ attains squared amplitude of order $s_*$ for every pair of sizes. This matches the rate with known sizes and answers the adaptation question following Proposition~2 of Knight and Chhor~\cite{KC} up to constants.

\textbf{Mixtures over shapes.}
The difficulty is that mixing detectable alternatives can erase a signal. Consider shifts $t e_i$ of $N(0,I_d)$ along the coordinate axes. At $t^2=(\log d)/2$ a test that knows $i$ has vanishing error. But the uniform mixture has likelihood second moment $1+(e^{t^2}-1)/d=1+o(1)$, forcing summed risk at least $1-o(1)$ on the union. For rectangles we must control priors that mix over both locations and shapes, with each shape at its own critical amplitude.

\textbf{Many weak blocks.}
A profile lists the shapes and relative strengths of all $m$ blocks. In Section~\ref{sec:6.4} we construct $m=\lfloor\sqrt n/\log n\rfloor$ one-row blocks of distinct widths and strengths in an $n\times n$ array. Keeping all of them reduces the squared amplitude scale from order $\log\log n$ for the best subcollection of at most $m^{1-\eta}$ blocks to order $\log\log\log n$, for any fixed $0<\eta<1$. At the full threshold, pairs of distinct blocks contribute $1-o(1)$ of the overlap sum.

\textbf{Risk in the critical window.}
For $m$ disjoint $k\times k$ squares with means at least $\mu$ in an $n\times n$ array, let $u$ be the standard normal quantile with upper tail $\binom nk^{-2}$. Theorem~\ref{theorem3} gives summed risk $\Phi_{\rm N}(u-k\mu)^m+o(1)$ for $m=n^{o(1)}$ and $k$ up to a small power of $n$, where $\Phi_{\rm N}$ is the standard normal distribution function. The product is the chance that all $m$ standardized signal sums fall below $u$ at the least favorable mean.

\textbf{Two uses of the same overlap.}
Section~\ref{sec:2.2} extends (\ref{eq:1}) by summing over ordered block pairs. The sum appears as the first contribution beyond one in a mixture second moment. To bound the higher products we count distinct labels under the packing conditions in Section~\ref{sec:2.1}. Only the lower-bound prior uses packing. The test allows shared labels whenever blocks share no observations.

The same sum is a squared norm of moment tensors. We find one linear functional that is large on the moment vector of every critical signal. Linearity preserves this bound under mixing. The construction works because at each order polynomially many label counts suffice and the relevant coefficients become nonnegative after reweighting repeated coordinates.

\textbf{Scope and structure.}
Theorem~\ref{theorem1} uses only the ambient geometry and $\epsilon$. Its likelihood test optimizes over priors, so the guarantee is information-theoretic. Supplement~S3 gives an explicit alternative using complex polynomials whose degrees can grow with the array. Section~\ref{sec:8} identifies a regime admitting a linear-time test.

Theorem~\ref{theorem2} converts a second moment bound at half amplitude into a bound on the affinity at full amplitude. It also gives the fixed-direction detection radius (Corollary~\ref{corollary3}). Sections~\ref{sec:4}--\ref{sec:6} establish and interpret the rates up to constants. To resolve the risk within the critical window, the scan in Theorem~\ref{theorem3} uses a public menu of shapes and sign models and a bound on the count. Under size restrictions it attains additive $o(1)$ accuracy uniformly over that menu. Section~\ref{sec:7.2} returns to Theorem~\ref{theorem2} and uses the risk curve to locate the slack along the attenuation path by integrating Gaussian logarithmic Sobolev deficits.

\subsection{Relation to prior work}\label{sec:1.1}

Butucea and Ingster~\cite{BI} obtain sharp asymptotic boundaries and adaptive scans under growth conditions. The nonasymptotic results of Knight and Chhor~\cite[Theorem~1 and Proposition~2]{KC} link each planted side length to both ambient dimensions in the adaptive case. Corollary~\ref{corollary2} removes these restrictions even if one dimension stays bounded. For tensor clustering see Luo and Zhang~\cite{LZ}.

For multiple equal squares see Dadon et al.~\cite{DHB}. The inhomogeneous model of Oren-Loberman et al.~\cite[Section~2]{Oren} assigns prescribed templates to random equal-sized blocks by a uniform bijection under mean or variance shifts. With fixed variance we allow arbitrary shapes and require power for the worst placement and allocation of mass or energy within each block. This requires controlling mixtures over profiles in addition to the overlaps within each profile studied in combinatorial testing \cite{ABL}.

For planted cliques and hypercliques, Choi, Patil and Rinaldo~\cite{CPR} give strong-detection thresholds at polynomial resolution. On common fixed-size orbits Section~\ref{sec:6.2} recovers both powers and retains logarithmic factors at fixed error. The upper bound extends to nonflat signals and shared labels.

Bhamidi, Dey and Nobel~\cite[Theorem~2.1]{BDN} study extreme submatrix averages under the null. Submatrix truncation appears in Butucea and Ingster~\cite[Section~5]{BI} and in the proof for a fixed square in Goswami and Mukherjee~\cite[Section~7]{GM}. Their center risk is $1/2$ for one fixed square or cube \cite[Theorems~2.6 and~2.7(3)]{GM}. To handle accumulating intersections as counts grow, we truncate on whole blocks and their shared parts and control collisions under likelihood weighting.

\textbf{The fixed-direction problem.}
Abdalla, Paouris and Vershynin (APV)~\cite[Proposition~2.1 and Theorem~4.4]{APV} obtain a lower bound on the Gaussian detection radius from pairwise correlations and match it for regular direction sets. Corollary~\ref{corollary3} answers the question in their Remark~4.13 for every nonempty subset of the sphere when the direction is fixed before observing the noise. For infinite sequences see Lev, Peled and Peres~\cite[Theorems~3.1--3.2 and Section~7.3]{LPP}.

Nagda and Wein~\cite[Lemma~B.1 and (26)]{NW} use translated reverse hypercontractivity to boost a bounded test. We apply Gaussian reverse H\"older \cite[Theorem~1(ii) and Section~3.3]{CDP} to an inverse likelihood, canceling the mixing density to compare two amplitudes.

\section{Model and results}\label{sec:2}

\subsection{Two families of blocks}\label{sec:2.1}

On a finite coordinate set $\Omega$ we observe independent Gaussian variables with known unit variance,

\begin{equation*}
Y=\theta+G,\qquad G\sim N(0,I_{|\Omega|}).
\end{equation*}

The null is $\theta=0$. We fix the order $r$ and consider two geometries.

\begin{itemize}
\item \textbf{Array.} $\Omega=\prod_{a=1}^r[n_a]$, $r\ge1$. A block of shape $k=(k_1,\ldots,k_r)$ is $B=\prod_{a=1}^r S_a$ with $|S_a|=k_a\ge1$. Its volume is $v(k)=\prod_a k_a$.
\item \textbf{Uniform hypergraph.} $\Omega=\binom{[n]}r$, $r\ge2$. A block of size $k\ge r$ is the full set $B=\binom Sr$ of hyperedges of a $k$-vertex set $S$. Here $v(k)=\binom kr$. The case $r=2$ is an undirected graph with one independent observation per unordered edge.
\end{itemize}

A profile $\mathcal P=((k_i,a_i))_{i=1}^m$ specifies shapes and relative amplitudes $a_i\ge0$, at least one positive. In the array case $k_i=(k_{i1},\ldots,k_{ir})$. Write $v_i=v(k_i)$.

\textbf{Signals and placements.} We require \emph{coordinate-disjoint supports}. For example, two rectangles may share a row if they use disjoint columns, since no observed entry then occurs twice. For the lower bound we use an \emph{axis-disjoint placement}, in which the label sets along every axis are disjoint, or disjoint vertex sets for hypergraphs. Such a placement exists under the full packing condition

\begin{equation}\label{eq:2}
\sum_i k_{ia}\le n_a\quad\text{for each array mode }a,
\qquad\text{or}\qquad
\sum_i k_i\le n\quad\text{in the hypergraph model}.
\end{equation}

We use these placements to construct a \emph{packing prior} for a lower bound. The test must still cover all coordinate-disjoint signals. For arrays two alternative sufficient conditions for the lower bound are useful.
\begin{itemize}
\refstepcounter{packing}\label{pack:A}\item[(\thepacking)] On some axis, say the first, $k_{i1}=1$ for all $i$ and $m\le n_1$. The remaining widths are unrestricted.
\refstepcounter{packing}\label{pack:B}\item[(\thepacking)] There is a nonempty set $I$ of axes with $\sum_i k_{ia}\le n_a$ for $a\in I$. On every other axis $k_{ia}\ge c_0 n_a$ for all $i$, with a fixed $0<c_0\le1$.
\end{itemize}
For instance, a single $2\times2$ square satisfies (\ref{eq:2}) and has no singleton axis. Conversely $n$ blocks of size $1\times\lfloor\sqrt n\rfloor$ in an $n\times n$ array satisfy (\ref{pack:A}) despite violating (\ref{eq:2}) for large $n$. Condition (\ref{pack:B}) includes (\ref{eq:2}) by taking all axes and also allows $\lfloor n/2\rfloor$ blocks of size $2\times\lceil n/3\rceil$.

Let $\mathcal B(\mathcal P)$ be the family of ordered coordinate-disjoint placements with the indicated shapes. Throughout, it is nonempty. For a common multiplier $t>0$, both models require all block constraints to hold on one placement $B=(B_i)_{i=1}^m$.

\begin{equation}\label{eq:3}
\begin{aligned}
\mathcal A_+(\mathcal P,t)&=\bigcup_{B\in\mathcal B(\mathcal P)}
 \left\{\theta\ge0:\ \sum_{c\in B_i}\theta_c\ge v_i t a_i\ \ \forall i\right\},\\
\mathcal A_\pm(\mathcal P,t)&=\bigcup_{B\in\mathcal B(\mathcal P)}
 \left\{\theta:\ \sum_{c\in B_i}\theta_c^2\ge v_i t^2 a_i^2\ \ \forall i\right\}.
\end{aligned}
\end{equation}

The sign constraint in the positive model applies to the whole vector. The signed model measures amplitude by the within-block root mean square and permits arbitrary outside means. All bounds also hold when the outside means must vanish.

We measure risk by $R(\phi,\mathcal A)=P_0(\phi=1)+\sup_{\theta\in\mathcal A}P_\theta(\phi=0)$. Statements about a single adaptive test refer to one deterministic Borel rule for given ambient geometry and target error.

\subsection{A computable threshold}\label{sec:2.2}

Draw two blocks independently and uniformly with shapes indexed by $i,j$. Write $H_{ij}$ for the number of observations they share. A diagonal term $H_{ii}$ therefore compares two independent placements of the same shape. In detail,

\begin{equation}\label{eq:4}
H_{ij}=
\begin{cases}
\prod_{a=1}^r X_a,\quad X_a\sim\mathrm{Hyp}(n_a,k_{ia},k_{ja})\text{ independent}, &\text{array},\\[2mm]
\binom Xr,\quad X\sim\mathrm{Hyp}(n,k_i,k_j), &\text{hypergraph}.
\end{cases}
\end{equation}

$\mathrm{Hyp}(N,k,k')$ counts marked objects in a uniform sample of $k'$ objects without replacement from $N$ of which $k$ are marked. A binomial coefficient is zero when the upper integer is smaller than the lower one.

Put $b_+(x)=e^x$, $b_\pm(x)=\cosh x$ and $p_+=1$, $p_\pm=2$. For $\sigma\in\{+,\pm\}$ define

\begin{equation}\label{eq:5}
D_\sigma(t;\mathcal P)
=\sum_{i,j=1}^m E\left[b_\sigma(t^2 a_i a_j)^{H_{ij}}-1\right],
\qquad D_\sigma(t_\sigma;\mathcal P)=1 .
\end{equation}

A block with positive amplitude can coincide with its independent copy. Its diagonal term makes $D_\sigma$ strictly increasing from zero to infinity, so continuity gives a unique $t_\sigma=t_\sigma(\mathcal P)$. Only marginal pair laws enter (\ref{eq:5}). The notation $\asymp_r$ allows constants depending on $r$ and any other explicitly fixed quantities.

\textbf{Quantifiers.} We compare one test on the entire union in (\ref{eq:6}) with the best test given a specific profile in (\ref{eq:7}).

\begin{theorem}[Simultaneous sharp rates]\label{theorem1} Fix $0<\epsilon<1/2$. There exist $C_0(r)\ge1$, $c_{r,\epsilon}>0$ and a single test $\phi$ depending only on the ambient geometry and $\epsilon$ with the following properties. Write
\[
 C_{r,\epsilon}=2 C_0(r)\sqrt{2\log_2(4/\epsilon)} .
\]

\begin{enumerate}
\item Simultaneously for both classes, all numbers of blocks, shapes and amplitudes admitting the placements in (\ref{eq:3}),
\begin{equation}\label{eq:6}
R\!\left(\phi,\bigcup_{\sigma,\mathcal P}
\mathcal A_\sigma(\mathcal P,C_{r,\epsilon}t_\sigma(\mathcal P))\right)\le\epsilon .
\end{equation}
\item For each sign model and each fixed profile satisfying (\ref{eq:2}), (\ref{pack:A}) or (\ref{pack:B}), allowing $c_{r,\epsilon}$ to depend also on $c_0$ in (\ref{pack:B}),
\begin{equation}\label{eq:7}
\inf_\psi R\!\left(\psi,\mathcal A_\sigma(\mathcal P,c_{r,\epsilon}t_\sigma(\mathcal P))\right)
\ge1-\epsilon .
\end{equation}
\end{enumerate}
The lower bound holds for unknown locations even if the test knows the profile and sign model. It holds with zero outside means and flat nonnegative blocks for $+$ or constant blockwise magnitudes with arbitrary signs for $\pm$. Only the lower bound uses packing. The order of $C_{r,\epsilon}$ as $\epsilon\downarrow0$ is necessary uniformly over profiles.
\end{theorem}

The rule combines likelihood tests against affinity-maximizing priors on two compact boundaries, one per sign model (Section~\ref{sec:5.4}). Section~\ref{sec:8} and Supplement~S3 discuss computation.

\textbf{Zero amplitudes.} Deleting blocks with $a_i=0$ preserves (\ref{eq:5}) but can enlarge the set of feasible placements of the active blocks. In a $2\times2$ array, an inactive $1\times2$ block forces two active singletons into the same row. For (\ref{eq:7}) it suffices to check packing on the active blocks if every placement in the resulting prior extends to a full placement. Completing it with zero means then leaves the mixture law unchanged.

\textbf{Proof roadmap.} By Theorem~\ref{theorem2} we need a lower bound on the excess second moment of every mixture likelihood at half amplitude. We express that excess as a squared norm. After projection, moment vectors have nonnegative coordinates on polynomially many support types per degree. A constant dilation then makes one linear functional large on all profiles. The converse uses packing to control joint factorial moments by marginal ones. A single packed axis can suffice under (\ref{pack:A}) or (\ref{pack:B}).

Consequently the price of adaptation stays bounded for fixed error and order under these conditions, with $c_0$ fixed in (\ref{pack:B}).

For any fixed target sum risk $\eta\in(0,1)$, choose $\epsilon<\min(\eta,1-\eta)$. Thus (\ref{eq:6})--(\ref{eq:7}) also bound the infimum of amplitudes giving risk strictly below $\eta$, as in the separation convention of Knight and Chhor.

\begin{corollary}[Equal shapes, aggregate signals]\label{corollary1} Suppose all $m$ shapes equal $k$, with common volume $v$. Write $H$ for (\ref{eq:4}) with identical shapes. Let $\mathbf1$ be the all-ones vector of length $m$ and let $s_*$ solve

\begin{equation}\label{eq:8}
m^2(E e^{s_* H}-1)=1 .
\end{equation}

Under (\ref{eq:2}), (\ref{pack:A}) or (\ref{pack:B}), the squared per-entry minimax amplitudes, up to constants depending only on $r,\epsilon$ and on $c_0$ in (\ref{pack:B}), are

\begin{equation}\label{eq:9}
\boxed{\quad \mu_{+,*}^2\asymp s_*,\qquad
 \mu_{\pm,*}^2\asymp\operatorname{arcosh}(e^{s_*})
 \asymp \sqrt{s_*}+s_* .\quad}
\end{equation}

For these equal shapes the same rates hold if one assumes only $\sum_{c\in\cup_i B_i}\theta_c\ge mv\mu$ with $\theta\ge0$, or $\sum_{c\in\cup_i B_i}\theta_c^2\ge mv\mu^2$ with arbitrary signs. The test in Theorem~\ref{theorem1} suffices. A separate proof for equal shapes is given in Supplement~S2.
\end{corollary}

\begin{proof}[Proof of Corollary~\ref{corollary1} assuming Theorem~\ref{theorem1}] Flat blocks give the lower bounds. For the upper bounds take the actual means or root mean squares of the blocks as the vector of amplitudes. Expanding (\ref{eq:5}) in nonnegative powers shows that its coefficients involve $(\sum_i a_i^\ell)^2$ in the positive case and $(\sum_i a_i^{2\ell})^2$ in the signed case, for integers $\ell\ge1$. Convexity bounds these from below by the equal-amplitude expressions under the aggregate constraints. For a vector $a$ let $\mathcal P_a=((k,a_i))_{i=1}^m$. Write $C=C_{r,\epsilon}$ and $u_\sigma=t_\sigma(\mathcal P_{\mathbf1})$. At aggregate amplitude $\mu\ge C u_\sigma$, convexity applied to the actual vector $a$ gives $D_\sigma(1/C;\mathcal P_a)\ge D_\sigma(u_\sigma;\mathcal P_{\mathbf1})=1$. Thus the root for the actual vector is at most $1/C$, as required in (\ref{eq:6}). Finally $\log\cosh x\asymp\min(x^2,x)$ for $x\ge0$. \end{proof}

\textbf{Why equal shapes matter.}
A total constraint need not preserve the threshold for a heterogeneous profile. In dimension $N$ take two disjoint blocks of sizes $1,N-1$ and weights $(1,0)$. Then $t_+^2=\log(1+N)$. If only the total mass $Ct_+$ is required, the constant mean $Ct_+/N$ on every entry is allowed. Its squared norm is $C^2\log(1+N)/N\to0$, so even this simple alternative approaches the null in total variation. For a total energy constraint the same obstruction holds with $t_\pm^2=\operatorname{arcosh}(1+N)$. Use independent fair signs of magnitude $Ct_\pm/\sqrt N$. The mixture second moment lies between one and $\exp(C^4t_\pm^4/(2N))\to1$, since it equals $\cosh(C^2t_\pm^2/N)^N$.

\begin{corollary}[Adaptation for a single rectangle]\label{corollary2} Take $r=2$, $m=1$, $a_1=1$ and require each in-block entry to be at least $\mu$ and each outside entry to vanish. For every pair of ambient dimensions and every pair of side lengths, (\ref{eq:1}) is the squared-amplitude rate. One test attains summed risk at most $\epsilon$ for all sizes when
\[
 \mu\ge 4\sqrt{\frac{2\log(2/\epsilon)}{\log(47/20)}}\,\sqrt{s_*}.
\]
\end{corollary}

The lower bound follows by restricting (\ref{eq:7}) to flat blocks. The inclusion in (\ref{eq:3}) already gives the adaptive upper rate. Section~\ref{sec:3.3} proves the displayed constant directly. To compare with the oracle rate in \cite[Definitions~1--3]{KC}, put
\[
 \psi_{12}=\frac1{k_1}\log\left(1+
 \frac{n_2}{k_2^2}\log\left(e\binom{n_1}{k_1}\right)\right),\qquad
 \varphi_{12}=\frac{n_1}{k_1^2}\log(1+n_2/k_2^2)
\]
and interchange the indices for the reverse order. Theorem 1 of
\cite{KC} and our oracle bounds concern the same minimax separation.
At any fixed risk in $(0,1)$, combining the lower bound of either paper
with the upper bound of the other gives
$s_*\asymp\min\{\psi_{12}+\psi_{21},\varphi_{12},\varphi_{21}\}$.
For adaptation to unknown sizes, Proposition~2 of Knight and Chhor~\cite{KC} assumes $n_1\wedge n_2\ge8$, $k_1\wedge k_2\ge3$ and $k_i+\log\log n_j\ge C'\log\log n_i$ for both $i\ne j$ and a fixed $C'>0$.
With $n_2=8$ and $k_1=k_2=3$ the left side for $i=1$ stays bounded as $n_1$ grows. Corollary~\ref{corollary2} covers this regime by optimizing over priors. The resulting guarantee is information-theoretic.
\section{A Gaussian comparison and a common moment certificate}\label{sec:3}

For a set of shifts, \emph{energy} denotes the smallest second moment of a mixture likelihood. In (\ref{eq:3}) we use signal energy in its usual sense of squared Euclidean norm. For a nonempty compact set
$A\subset\mathbb R^d$ let $\ell_u(x)=\exp(u^\top x-\|u\|^2/2)$,
$L_\pi=\int\ell_u\,d\pi(u)$, and let $\theta,\theta'$ be independent with law $\pi$. Define
\[
 \mathsf{Aff}(A)=\max_\pi E_0\sqrt{L_\pi},
 \qquad \mathcal E(A)=\min_\pi E_{\pi\otimes\pi}e^{\theta^\top\theta'} .
\]
If $\sup_{u\in A}\|u\|\le R_0$, then
$e^{-R_0\|x\|-R_0^2/2}\le L_\pi(x)\le e^{R_0\|x\|}$. Thus weak convergence of priors gives $L^2(P_0)$ convergence of likelihoods by domination. Compactness gives both extrema.
The Ingster--Suslina identity gives $E_0 L_\pi^2=E e^{\theta^\top\theta'}$ \cite{IS,PW}. The affinity test below fits the projection framework of Goldenshluger, Juditsky and Nemirovski~\cite{GJN}. Theorem~2 of Vera-Sig\"uenza and Esposito~\cite{VE} applies at order $1/2$ to the singleton null and the compact convex family of all mixtures on $A$. Lee and Ma~\cite[Theorem~1]{LM} compare divergences between prescribed Gaussian mixtures at one scale, with constants depending on the support radius.

A distant shift can dominate the second moment of a given prior even when most of its affinity comes from shifts near the null (Remark~\ref{remark1}). We therefore reweight each shift by its contribution to affinity before halving the amplitude. For a maximizing prior this reweighting leaves the law unchanged.

\begin{theorem}[Affinity and energy via Gaussian reverse H\"older]\label{theorem2}
For every such $A$,
\begin{equation}\label{eq:10}
\mathcal E(A/2)\le\mathsf{Aff}(A)^{-2}\le\mathcal E(A).
\end{equation}
A likelihood test against any maximizing-affinity prior has both errors bounded by $\mathsf{Aff}(A)$, uniformly over $A$. The factor $1/2$ on the left cannot be increased even with a fixed multiplicative constant uniform over $A$.
\end{theorem}
\begin{proof}
For an arbitrary prior $\pi$ on $A$, set $a_\pi=E_0\sqrt{L_\pi}$ and $h_\pi(u)=E_0(\ell_u/\sqrt{L_\pi})$. Since $\int h_\pi\,d\pi=a_\pi$, the measure $d\pi^\sharp=(h_\pi/a_\pi)\,d\pi$ is a probability. When $\pi$ maximizes affinity, write $a_*=\mathsf{Aff}(A)=a_\pi$. The right derivative toward $\delta_u$ is $(h_\pi(u)-a_*)/2$. The envelopes above justify differentiation since the perturbed likelihood is at least $L_\pi/2$ for perturbations at most $1/2$. Optimality and averaging give
\begin{equation}\label{eq:11}
 h_\pi(u)\le a_*\quad (u\in A),\qquad h_\pi(u)=a_*\quad\pi\text{-almost surely}.
\end{equation}
In this case $\pi^\sharp=\pi$. The rule $L_\pi\ge1$ has false-alarm probability at most $a_*$ and miss probability at most $h_\pi(u)$ under $N(u,I)$ by $1_{\{L_\pi<1\}}\le L_\pi^{-1/2}$.

\textbf{Reduction to Gaussian reverse H\"older.}
For any prior $\pi$, generate $X=u+G$, $Y=X/2+\sqrt{3}\,G'/2$ conditional on $u\sim\pi$, with $G,G'$ independent standard Gaussians. Write $E_v$ for expectation under $N(v,I_d)$. For nonnegative $g$ of unit $L^2(P_0)$ norm, Cauchy--Schwarz gives $E_{u/2}g\le\|\ell_{u/2}\|_2<\infty$. At fixed $u$, apply Chen, Dafnis and Paouris~\cite[Theorem~1(ii)]{CDP} to bounded truncations of $1/L_\pi(X)$ and $g(Y)^2$, absorbing translations into the functions. The centered block covariance has eigenvalues $1/2,3/2$, so we may use exponent $1/2$ for both functions. As the cutoffs increase, monotone convergence gives
\[
 E\left[\left.\frac{g(Y)^2}{L_\pi(X)}\,\right|\,u\right]
 \ge h_\pi(u)^2(E_{u/2}g)^2 .
\]
Averaging over $u$ gives $X$ density $L_\pi$ relative to $P_0$, which cancels the reciprocal likelihood. The conditional transition from $X$ to $Y$ preserves $P_0$, so the left side averages to $E_0g^2=1$. Cauchy--Schwarz gives
\[
 1\ge\int h_\pi(u)^2(E_{u/2}g)^2\,d\pi(u)
 \ge a_\pi^2\left(E_0[g\,L_{\pi^\sharp,1/2}]\right)^2 ,
 \qquad L_{\nu,s}=\int\ell_{su}\,d\nu(u).
\]
Take $g=L_{\pi^\sharp,1/2}/\|L_{\pi^\sharp,1/2}\|_2$ to obtain
$a_\pi^2 E_0 L_{\pi^\sharp,1/2}^2\le1$.
This proves the left bound in (\ref{eq:10}) upon maximizing $a_\pi$.

Supplement~S1 proves the left inequality independently by Gaussian rotation and characterizes equality by $\operatorname{proj}_{\operatorname{conv} A}(0)\in A$.

For the right inequality apply H\"older to any prior $\nu$,
\[
 1=E_0 L_\nu\le (E_0\sqrt{L_\nu})^{2/3}(E_0L_\nu^2)^{1/3},
\]
and minimize the second moment. For $A=\{u\}$ the left side and middle of (\ref{eq:10}) both equal $e^{\|u\|^2/4}$. A larger scaling than $1/2$ gives an unbounded ratio as $\|u\|\to\infty$.
\end{proof}

\begin{remark}[Failure without reweighting]\label{remark1}
Write $B_\pi=a_\pi^2 E_{\pi\otimes\pi}e^{\theta^\top\theta'/4}$. Take $\pi=(\delta_1+\delta_R)/2$ on the line, $R>1$. The first atom gives $a_\pi\ge 2^{-1/2}e^{-1/8}$, and the second atom paired with itself gives
\[
 B_\pi\ge \tfrac18 e^{(R^2-1)/4}\longrightarrow\infty.
\]
Supplement~S1 gives an equal-norm example in the plane with growing radius.
\end{remark}

\subsection{General fixed-direction detection}\label{sec:3.1}

For nonempty $T\subset S^{d-1}$ take independent $\theta,\theta'\sim\pi$ and real orders $q\ge1$, extending the factorial by the gamma function. Define
\[
 \kappa(T)=\inf_\pi\sup_{q\ge1}
 \left(\frac{E|\langle\theta,\theta'\rangle|^q}{\Gamma(q+1)}\right)^{1/q}.
\]
The infimum is over laws supported on $T$, and one may equivalently use finite priors on $T$. Indeed, finite priors on $T$ are weakly dense in all laws on $\overline T$. On any bounded interval of orders the expression is jointly continuous in the law and $q$, and the tail is bounded uniformly by $\Gamma(q+1)^{-1/q}\to0$. Thus the supremum is continuous on the compact space of laws on $\overline T$ and its minimum there equals $\kappa(T)$. The second moment of the overlap is at least $1/d$ by the trace and squared Hilbert--Schmidt norm of $E\theta\theta^\top$.

\begin{corollary}[APV radius]\label{corollary3}
Consider testing $N(0,I_d)$ against $N(-tu,I_d)$ with $u\in T$ fixed before observing the noise, as in APV~\cite[(1.1)]{APV}. Reflection makes the sign immaterial. With each worst-case error bounded by $0.1$, the critical radius satisfies
\begin{equation}\label{eq:12}
 (2\kappa(T))^{-1/2}\le \rho(T)\le8\kappa(T)^{-1/2}.
\end{equation}
\end{corollary}
\begin{proof}
Replace $T$ by $\overline T$ throughout the proof. This preserves $\kappa$ by the preceding argument and the worst error of every test by total variation continuity of Gaussian translations. All minimizing laws below are taken on the closure.
For $C=\langle\theta,\theta'\rangle$ and integer $j\ge0$,
$EC^j=\|E\theta^{\otimes j}\|^2\ge0$. Write $m_\pi(s)=Ee^{sC}$. Then
$Ee^{s|C|}\le2E\cosh(sC)\le2m_\pi(s)$ for $s\ge0$. For $s>0$, set $b=\log 2/\log(2m_\pi(s))$. Concavity gives $Ee^{bs|C|}\le2$. Tail integration yields $E|C|^q\le2\Gamma(q+1)/(bs)^q$. Therefore
$m_\pi(s)\ge2^{s\kappa(T)/2}/2$. At $s=t^2/4$ Theorem~\ref{theorem2} bounds both errors by $\sqrt2\,2^{-t^2\kappa(T)/16}$. For the lower bound take a law on $\overline T$ attaining $\kappa(T)$. If $t^2\kappa(T)\le1/2$, its likelihood second moment is at most $\sum_{j\ge0}(t^2\kappa(T))^j\le2$, so the mixture is within $1/2$ in total variation of the null. The two worst-case errors thus sum to at least $1/2$, and their maximum is at least $1/4>0.1$. The argument also works for integer orders.
\end{proof}

This answers the minimax question in \cite[Remark~4.13]{APV}. A deterministic test attains the minimum feasible radius. For completeness Supplement~S1 proves this assertion and gives an open arc on which the minimizing prior itself is not attained.

\subsection{A certificate for a union}\label{sec:3.2}

Let $\mathcal H=\bigoplus_{q\ge1}(\mathbb R^d)^{\otimes q}$ with the usual Hilbert norms on ordered tensors. Put $\Phi_q(\theta)=\theta^{\otimes q}/\sqrt{q!}$ and $\Phi=(\Phi_q)_{q\ge1}$. Expansion of the exponential yields

\begin{equation}\label{eq:13}
\langle\Phi(x),\Phi(y)\rangle=e^{x^\top y}-1,\qquad
\mathcal E(A)=1+\min_\pi\|E_\pi\Phi(\theta)\|^2 .
\end{equation}
A \emph{certificate} is a vector with uniformly positive inner product against the relevant moment vectors. It separates every mixture from zero by linearity. This is the usual convex geometry of feature means (see, e.g., \cite{BLO}). The work for our problem lies in finding one such vector uniformly in the block profile. The test need not evaluate the vector on noisy data.

\begin{lemma}[One certificate for a union]\label{lemma1} Let $A\subset\mathbb R^d$ be nonempty and compact and let $\tau\ge0$. If a fixed nonzero $U\in\mathcal H$ satisfies $\langle U,\Phi(\theta/2)\rangle\ge \tau\|U\|$ for every $\theta\in A$, the likelihood test from Theorem~\ref{theorem2} has each error at most $(1+\tau^2)^{-1/2}$.
\end{lemma}

Integrate the inequality against any prior on $A$ and apply Cauchy--Schwarz in (\ref{eq:13}), then (\ref{eq:10}). We will choose $U$ independently of the profile. This lets us integrate the same inequality even for a prior supported on many shapes. The Gaussian comparison turns that bound into control of both testing errors.

\subsection{A direct proof for one rectangle}\label{sec:3.3}

\begin{proof}[Proof of the constant in Corollary~\ref{corollary2}]
Let $A_0$ consist of all flat positive rectangles at their own critical amplitudes $\sqrt{s_*(k)}$, over both sizes and locations. Average any prior on $A_0$ over row and column permutations. This can only decrease the squared norm in (\ref{eq:13}) by convexity and orthogonal invariance. Conditional on size, the placement is now uniform.

A coordinate of an order-$\ell$ tensor is indexed by a \emph{word}, an ordered list of $\ell$ observed entries, with repetitions allowed. Its \emph{type} is the pair $(h_1,h_2)$ counting distinct rows and columns. For example, $((1,1),(1,2))$ uses a single row, so its type is $(1,2)$. Changing the second entry to $(2,2)$ adds a row and changes the type to $(2,2)$. In the conditional mean tensor the coordinate equals
\[
 \frac{s_*(k)^{\ell/2}}{\sqrt{\ell!}}
 \frac{(k_1)_{h_1}(k_2)_{h_2}}{(n_1)_{h_1}(n_2)_{h_2}},
\]
where $(n)_h$ is a falling factorial. Use normalized indicators of the attained types as orthonormal vectors. For each size the coefficients in this basis are nonnegative and their squared sum over all positive orders is one by (\ref{eq:1}) and (\ref{eq:13}). Their sum is therefore at least one. This lower bound persists for the mixture coefficients $c_{\ell h}$.

There are at most $\ell^2$ types at order $\ell$. Weighted Cauchy--Schwarz gives
\[
 1\le\Big(\sum_{\ell,h}c_{\ell h}\Big)^2
 \le\Big(\sum_{\ell\ge1}\ell^2 4^{-\ell}\Big)
        \sum_{\ell,h}4^\ell c_{\ell h}^2
 =\frac{20}{27}\sum_{\ell,h}4^\ell c_{\ell h}^2 .
\]
The final sum is the squared norm after doubling the amplitude. Hence $\mathcal E(2A_0)\ge1+27/20=47/20$. For $c\ge1$, Jensen and Theorem~\ref{theorem2} give
\[
 \mathcal E(2c A_0)\ge (47/20)^{c^2},\qquad
 R(\phi,4c A_0)\le 2(47/20)^{-c^2/2}.
\]
Take $c^2=2\log(2/\epsilon)/\log(47/20)$. The mixture likelihood is nondecreasing in every entry, so the same power holds for all permitted elevations.
\end{proof}

A factor of two in amplitude preserves a rate up to constants. To see what that factor costs in the critical window, Section~\ref{sec:7.2} evaluates the logarithmic gap in the left inequality of (\ref{eq:10}).

\section{Lower bound by packing and factorial moments}\label{sec:4}

Under (\ref{eq:2}), fix one placement with disjoint label sets along each axis. To draw a uniform placement of this kind, permute the labels independently on each axis, using one vertex permutation for a hypergraph. A mixture second moment involves two independent placements. By symmetry we can hold the first fixed. Use value $ta_i$ on block $i$ and zero outside. In the signed model multiply each occupied entry by a fair sign independently across entries and replicas.

Write $Z_{ij}$ for the intersection of block $i$ of the first placement and block $j$ of the second, measured in observed entries. For arrays this is $\prod_a N_{ij}^{(a)}$, where $N_{ij}^{(a)}$ is the number of common labels on mode $a$. For hypergraphs it is $\binom{N_{ij}}r$. The pairwise marginal laws are those of $H_{ij}$ in (\ref{eq:4}). The joint law need not factor. Averaging the Gaussian likelihood products, then the independent signs, gives

\begin{equation}\label{eq:14}
1+\chi^2=E\prod_{i,j}(1+u_{ij})^{Z_{ij}},
\qquad u_{ij}=b_\sigma(t^2 a_i a_j)-1\ge0 .
\end{equation}

Coordinate disjointness puts each observation in at most one block pair, so the factors use disjoint sets of random signs.

\begin{lemma}[Dependent intersections]\label{lemma2} For arbitrary $u_{ij}\ge0$ under the packing prior,

\begin{equation}\label{eq:15}
1+\sum_{ij} E[(1+u_{ij})^{H_{ij}}-1]
\ \le\ E\prod_{ij}(1+u_{ij})^{Z_{ij}}
\ \le\ \prod_{ij} E(1+e^r u_{ij})^{H_{ij}} .
\end{equation}
\end{lemma}

\begin{proof} The lower bound is the linear part of a product of numbers each at least one. For the upper bound, consider one axis of size $n$ with disjoint groups of sizes $k_i$ on the left, $k_j$ on the right. Including the unused labels as an extra group gives the classical Fisher--Yates table law \cite{Sim}. Write $(n)_h=n(n-1)\cdots(n-h+1)$. Given an array of nonnegative integer counts $h_{ij}$, let $h_{i+},h_{+j}$ be its margins and $h=\sum_{ij}h_{ij}$. If $h_{i+}>k_i$ or $h_{+j}>k_j$ for any group, the joint factorial moment vanishes. Otherwise $h\le\sum_i k_i\le n$, so $(n)_h>0$, including $(n)_0=1$. Only in this feasible case do we form the ratio below. Assigning distinct source and target labels to the requested ordered matches under a uniform permutation gives

\begin{equation}\label{eq:16}
E\prod_{ij}(N_{ij})_{h_{ij}}
=\frac{\prod_i(k_i)_{h_{i+}}\prod_j(k_j)_{h_{+j}}}{(n)_h}
\le e^h\prod_{ij}E(N_{ij})_{h_{ij}}.
\end{equation}

For the inequality use $(k)_{a+b}\le(k)_a(k)_b$, $(n)_h\ge(n/e)^h$ and $(n)_v\le n^v$. The lower bound on $(n)_h$ follows by averaging the logarithms of the $h$ largest integers among $1,\ldots,n$ and using $n!\ge(n/e)^n$. The inequality between the two outer expressions in (\ref{eq:16}) also holds in every infeasible case by nonnegativity.

Expand $\binom{Z_{ij}}{q}$ as a polynomial with nonnegative coefficients in products of axis falling factorials. For an array, count each subset of $q$ distinct entries by the numbers $h_a$ of distinct labels used on its axes. Given those labels, its multiplicity depends only on $q$ and $(h_a)$, and $h_a\le q$. For a hypergraph count $q$ distinct edges by the size $h\le rq$ of their vertex union. The counts for fixed label numbers multiply $\prod_a\binom{N_{ij}^{(a)}}{h_a}$ or $\binom{N_{ij}}h$, respectively. This proves the stated nonnegativity, including the constant term at $q=0$.

In the binomial expansion of the middle expression in (\ref{eq:15}), apply the outer inequality of (\ref{eq:16}) on each axis. Its combined penalty is at most $e^{r\sum_{ij} q_{ij}}$. Reassemble the marginal polynomials to obtain (\ref{eq:15}). \end{proof}

The factor $e^r$ buys a coefficientwise comparison for arbitrary pair weights. This matters because even equal shapes can violate negative association of the full overlap table \cite[Remark~4 and (56)]{CPR}.

\textbf{Optimality in (\ref{eq:15}).}
The factor $e^r$ cannot be decreased uniformly even for the ordinary generating functions. In an array with $m$ labels per axis take $m$ singleton blocks. Use $u_{ii}=u$ and $u_{ij}=0$ for $i\ne j$. The coefficient of $u^m$ in the middle of (\ref{eq:15}) is $(m!)^{-r}$, since all $r$ permutations must match the indicated blocks. If the right side uses $C$ in place of $e^r$, its leading coefficient is $(C/m^r)^m$. Letting $u$ grow and then $m\to\infty$ forces $C\ge e^r$ by Stirling. For $m$ disjoint edges on $n=rm$ vertices the corresponding coefficients are $(r!)^m/n!$ and $(C/\binom nr)^m$. Again $C\ge(n)_r/(n!)^{1/m}\to e^r$. The extremal weights here are free parameters in (\ref{eq:15}).

\begin{remark}[What packing does]\label{remark2}
For one block (\ref{eq:2}) is automatic. For several blocks we use (\ref{eq:2}) to choose a prior for which a label cannot be reused across pairs on one side of the permutation. Actual alternatives may share labels. To see the risk of ignoring reuse, plant two singleton cells in the same uniformly chosen row of an $n$ by 2 matrix, assigning the columns by a random permutation. In two independent copies, the $2$ by $2$ overlap table is zero unless the rows agree. When they agree it is a permutation matrix. The joint generating function is $1+((1+u)^2-1)/n$. At $u=\sqrt n$ it tends to two, exceeding the proposed upper bound $(1+e^2u/(2n))^4$ in (\ref{eq:15}), which tends to one. Here the row coincidence forces two simultaneous intersections, which the marginal product counts as separate rare events.
\end{remark}

\textbf{Two partial packings for arrays.}
We prove (\ref{eq:15}) with $e^r$ replaced by $K_{\rm pack}$ for the following choices of prior. In all cases the two placements are independent copies, each individual block is uniform, and a packed axis ensures coordinate disjointness within each copy. The lower inequality of (\ref{eq:15}) therefore still holds.

\emph{A singleton axis.} Under (\ref{pack:A}), draw distinct first labels by a uniform injection. Independently draw all other supports uniformly, independently across blocks and axes. The table $J_{ij}=N_{ij}^{(1)}$ is a partial matching. Conditional on this table the residual intersections of its matched pairs are independent, since each source and each target is used at most once and the two copies are independent. Write $H_{ij}^{(-1)}$ for the product in (\ref{eq:4}) omitting axis one, with empty product one. Set $v_{ij}=E[(1+u_{ij})^{H_{ij}^{(-1)}}-1]$. Integrating the residual axes and applying (\ref{eq:16}) to the first axis gives
\[
 \begin{aligned}
 E\prod_{ij}(1+u_{ij})^{Z_{ij}}
 &= E\prod_{ij}(1+v_{ij})^{J_{ij}}\\
 &\le\prod_{ij}(1+e v_{ij}/n_1)
 \le\prod_{ij} E(1+e u_{ij})^{H_{ij}} .
 \end{aligned}
\]
Indeed the first-axis marginal is Bernoulli with mean $1/n_1$, independent of the other axes, and $(1+eu)^h-1\ge e((1+u)^h-1)$ for every integer $h\ge0$ and $u\ge0$. Thus $K_{\rm pack}=e$ irrespective of the other widths.

\emph{Wide axes.} Under (\ref{pack:B}), use independent uniform permutations on $I$ as in (\ref{eq:16}) and independent uniform supports for each block on the other axes. For $a\notin I$ and $0\le h\le\min(k_{ia},k_{ja})$ we have pointwise
\[
 \frac{(N_{ij}^{(a)})_h}{E(N_{ij}^{(a)})_h}
 =\frac{(N_{ij}^{(a)})_h(n_a)_h}{(k_{ia})_h(k_{ja})_h}
 \le\frac{(n_a)_h}{(k_{ja})_h}
 \le(e/c_0)^h .
\]
For larger $h$ both factorials being compared vanish. Multiply the pointwise bounds over pairs before taking expectations. Independence between axes and the expansion in Lemma~\ref{lemma2} give $K_{\rm pack}=e^{|I|}(e/c_0)^{r-|I|}$. No independence between pairs on a wide axis is needed.

\textbf{From intersections to risk.}
Use $K_{\rm pack}=e^r$ in (\ref{eq:2}), the indicated $K_{\rm pack}$ in (\ref{pack:A}) or (\ref{pack:B}), and $K_{\rm pack}=1$ for a single block since then (\ref{eq:14}) is a single marginal. Set $\gamma_\sigma=K_{\rm pack}^{1/(2p_\sigma)}$. All bounds in (\ref{eq:15}) hold coefficient by coefficient in the variables $u_{ij}$, as the proofs compare their nonnegative polynomial expansions. The first nonconstant power in $b_\sigma(x)$ is $x^{p_\sigma}$. Hence $b_\sigma(\gamma_\sigma^2 x)-1$ dominates $K_{\rm pack}(b_\sigma(x)-1)$ coefficient by coefficient. Substituting in (\ref{eq:14})--(\ref{eq:15}) and using $1+x\le e^x$ in each factor proves, also coefficientwise in $t$,

\begin{equation}\label{eq:17}
1+D_\sigma(t;\mathcal P)\le 1+\chi^2
\le\exp D_\sigma(\gamma_\sigma t;\mathcal P).
\end{equation}

For $0<c\le1$, $D_\sigma(ct_\sigma;\mathcal P)\le c^{2p_\sigma}$ by the power series. Thus at $t=ct_\sigma/\gamma_\sigma$, total variation is at most $\sqrt{\exp(c^{2p_\sigma})-1}/2$. Taking $c=\sqrt{\log(1+4\epsilon^2)}$ works for both models. Since the sum of testing errors against the mixture is at least one minus this distance, we obtain (\ref{eq:7}). Common multipliers are $c e^{-r/2}$ under (\ref{eq:2}), $c e^{-1/2}$ under (\ref{pack:A}) and $c(c_0/e)^{r/2}$ under (\ref{pack:B}). For signed signals alone (\ref{pack:A}) allows $c e^{-1/4}$.

\section{A universal upper bound}\label{sec:5}

Our goal is a single vector $U$ that works for every shape and every allocation inside the blocks. We start with the moments $V$ of a flat signal because their norms encode (\ref{eq:5}). To keep the lower bound when the signal is uneven, we reweight their coordinates to obtain $W$. We then group the coordinates by the labels they use, which lets us construct $U$ degree by degree without knowing the shape.

\subsection{Flat moments and test vectors}\label{sec:5.1}

Let $C_k$ be a uniform block of shape $k$. For each $\ell\ge1$ put

\begin{equation*}
V_{+,\ell}(k)=E\Phi_\ell(\ind_{C_k}),\qquad
V_{\pm,\ell}(k)=E\Phi_{2\ell}(\xi\odot\ind_{C_k}),
\end{equation*}

where $\ind_{C_k}$ is the indicator vector, $\odot$ denotes coordinatewise multiplication and $\xi$ has independent fair signs, independent of $C_k$. For a profile with absolute amplitudes $a_i$ let $D_\sigma(a)$ denote $D_\sigma(1;\mathcal P)$ with shapes understood. By independence in inner products of expectations and the exponential series,

\begin{equation}\label{eq:18}
D_\sigma(a)=\sum_{\ell\ge1}
\left\|\sum_i a_i^{p_\sigma\ell} V_{\sigma,\ell}(k_i)\right\|^2 .
\end{equation}

For each $k$, let $H$ have the overlap law of two independent uniform blocks of that same shape, and $A_\ell=E H^\ell/\ell!$, $\rho_k=\Pr(H>0)>0$. We have

\begin{equation}\label{eq:19}
\|V_{+,\ell}(k)\|^2=A_\ell,\qquad
\|V_{\pm,\ell}(k)\|^2=T_\ell:=E\bigl([z^{2\ell}]\,(\cosh z)^H\bigr) .
\end{equation}

Here and below $[z^j]$ denotes extraction of a power series coefficient, taken before expectation.

For positive means take $W_{+,\ell}(k)=V_{+,\ell}(k)$. For signed means define $W_{\pm,\ell}(k)$ by the identity

\begin{equation}\label{eq:20}
\left\langle\Phi_{2\ell}(x),W_{\pm,\ell}(k)\right\rangle
=\frac1{\ell!}E_{C_k}\left(\sum_{c\in C_k}x_c^2\right)^\ell .
\end{equation}

To specify this vector exactly, let $e_\alpha$ be the unit vector obtained by summing all ordered coordinate words with multiplicity vector $\alpha$ and dividing by the square root of their number. Then $\langle\Phi_{|\alpha|}(x),e_\alpha\rangle=x^\alpha/\sqrt{\alpha!}$, where $\alpha!=\prod_c\alpha_c!$. Write $p_k(\alpha)=\Pr(\operatorname{supp}\alpha\subseteq C_k)$ for the inclusion probability. The only nonzero coefficients in (\ref{eq:20}) are at $e_{2\alpha}$, $|\alpha|=\ell$, and equal $p_k(\alpha)\sqrt{(2\alpha)!}/\alpha!$. The corresponding coefficients of $V_{\pm,\ell}(k)$ equal $p_k(\alpha)/\sqrt{(2\alpha)!}$.

The required weights depend on how often a coordinate occurs. At $\ell=1$ the common factor is two, so $W_{\pm,1}=2V_{\pm,1}$. Already at $\ell=2$ the ratio $(2\alpha)!/\alpha!$ takes the values $12$ and $4$ for multiplicities $(2)$ and $(1,1)$ when both occur. These weights combine the monomials into a power of the sum of squares in (\ref{eq:20}).

Let $x$ be supported on a fixed block $B$ of shape $k$. Assume $x\ge0$ in the positive model, so odd powers are convex on the relevant half-line. Write $a$ for its within-block arithmetic mean in the positive case and its root mean square in the signed case. The group preserving $B$ acts transitively on its entries, so given $|B\cap C_k|=h$, each entry in $B$ has conditional inclusion probability $h/v(k)$. Apply conditional Jensen to the sum of $x_c$ or $x_c^2$, respectively. This gives

\begin{equation}\label{eq:21}
\left\langle\Phi_{p_\sigma\ell}(x),W_{\sigma,\ell}(k)\right\rangle
\ge a^{p_\sigma\ell} A_\ell .
\end{equation}

Reweighting changes the norm of the vector used in (\ref{eq:21}). We must bound this new norm in terms of the flat signed moment in (\ref{eq:19}) before we can use the overlap equation.

\subsection{The signed norm comparison}\label{sec:5.2}

\begin{lemma}\label{lemma3} There is a finite $K_r\ge1$ such that for every admissible shape, both sign models and all $\ell\ge1$,

\begin{equation}\label{eq:22}
\|V_{\sigma,\ell}(k)\|\,\|W_{\sigma,\ell}(k)\|
\le K_r^\ell A_\ell.
\end{equation}
\end{lemma}

\begin{proof} The positive case is equality with constant one. In the signed case, using two independent blocks in $p_k(\alpha)^2$, the coefficient identity $\sum_{a\ge0}\binom{2a}a z^a=(1-4z)^{-1/2}$ gives

\begin{equation}\label{eq:23}
\begin{aligned}
\|W_{\pm,\ell}(k)\|^2
&=E\bigl([z^\ell]\,(1-4z)^{-H/2}\bigr)\\
&=\frac{4^\ell}{\ell!}E (H/2)^{\overline\ell}
\le (8e)^\ell(A_\ell+\rho_k).
\end{aligned}
\end{equation}

The rising factorial $x^{\overline\ell}=x(x+1)\cdots(x+\ell-1)$ vanishes at zero. For $H>0$ use $(H/2)^{\overline\ell}\le(H+\ell)^\ell\le2^\ell(H^\ell+\ell^\ell)$ and $\ell!\ge(\ell/e)^\ell$.

We bound $T_\ell$ in two ways to exploit different sizes of the intersection. Use the coefficientwise inequality $\cosh z\preceq\exp(z^2/2)$ and the absolute bound $H$ on a sum of $H$ signs to obtain

\begin{equation}\label{eq:24}
T_\ell\le\min\{2^{-\ell} A_\ell,\ E H^{2\ell}/(2\ell)!\}.
\end{equation}

We prove the following estimate with $B_r=4^r$.

\begin{equation}\label{eq:25}
E H^{2\ell}\le B_r^\ell (E H^\ell)^2/\rho_k.
\end{equation}

Conditioning on a positive intersection is essential, as a rare Bernoulli overlap illustrates. We use the classical increasing failure rate property of discrete log-concave laws (see \cite{IFR}). Let $X$ have log-concave mass on an interval of positive integers and set $Q(t)=\Pr(X>t)$ for integers $t\ge0$. The tail starting at a support point divided by its mass there is nonincreasing, since it is a sum of products of successive nonincreasing mass ratios. Hence the hazard is nondecreasing, including any initial zero hazards. Thus $Q$ is log-concave and $Q(0)=1$. For independent copies $X_1,X_2$ and $j=\lfloor t/2\rfloor$,
\[
 Q(t)\le Q(2j)\le Q(j)^2=\Pr\{2\min(X_1,X_2)>t\}.
\]
Write $H^+$ for $H$ conditioned on $H>0$ and $H_1,H_2$ for independent copies of $H^+$. We claim that $H^+\le_{\rm st}2^r\min(H_1,H_2)$ in upper-tail order. Hypergeometric masses are log-concave by their successive ratios, and interval truncation preserves log-concavity. For arrays the factors remain independent after conditioning each to be positive. Multiply their comparisons using independent couplings and $\prod_a\min(x_a,y_a)\le\min(\prod_a x_a,\prod_a y_a)$. For hypergraphs condition the vertex overlap $X$ on $X\ge r$ and apply the comparison to $Y=X-r+1$. The map $g(y)=\binom{y+r-1}r$ is increasing and
\[
 H^+=g(Y),\qquad
 g(2y)/g(y)=\prod_{i=0}^{r-1}\frac{2y+i}{y+i}\le2^r.
\]
In either case $\min(H_1,H_2)^2\le H_1H_2$, so
\[
 E H^{2\ell}\le \rho_k 4^{r\ell} E(H_1H_2)^\ell
       =4^{r\ell}(E H^\ell)^2/\rho_k .
\]
By (\ref{eq:24}), (\ref{eq:25}) and $(2\ell)!\ge(\ell!)^2$, we have
$T_\ell\le\min\{A_\ell,B_r^\ell A_\ell^2/\rho_k\}$.
In multiplying (\ref{eq:23}) by $T_\ell$, use the first estimate for $A_\ell$ and the second for $\rho_k$. This gives $\|W_{\pm,\ell}\|^2 T_\ell\le(8e)^\ell(1+B_r^\ell)A_\ell^2$, proving (\ref{eq:22}) with $K_r=4\sqrt{eB_r}$.
\end{proof}

The exponential base $4^r$ in (\ref{eq:25}) is best possible for both geometries. Supplement~S2 proves this by taking a Poisson limit before letting the moment order grow. The optimal constant $K_r$ in (\ref{eq:22}) remains open.

\subsection{Polynomially many types at each order}\label{sec:5.3}

For a multiplicity vector $\alpha$ with $|\alpha|=\ell$, define its type $h(\alpha)$ for an array as the list of numbers of distinct axis labels among the coordinates in its support. For a hypergraph the type is the size of the union of the incident vertices. Then

\begin{equation}\label{eq:26}
p_k(\alpha)=
\begin{cases}
\displaystyle\prod_{a=1}^r \frac{(k_a)_{h_a}}{(n_a)_{h_a}}, &\text{array},\\[2mm]
\displaystyle\frac{(k)_h}{(n)_h}, &\text{hypergraph}.
\end{cases}
\end{equation}

Consequently $\ell^r$ types suffice for arrays and $r\ell$ for hypergraphs. All patterns with the same label counts share the inclusion probability in (\ref{eq:26}).

For each attained type $h$ define $E_{\sigma,\ell,h}$ by normalizing the following nonzero vector to unit norm:

\begin{equation*}
\sum_{\alpha:\,|\alpha|=\ell,\,h(\alpha)=h}
\frac{e_\alpha}{\sqrt{\alpha!}}\quad(+),\qquad
\sum_{\alpha:\,|\alpha|=\ell,\,h(\alpha)=h}
\frac{\sqrt{(2\alpha)!}}{\alpha!}\,e_{2\alpha}\quad(\pm).
\end{equation*}

Different types have disjoint supports. By (\ref{eq:20}), (\ref{eq:26}) and the positive-case definition, $W_{\sigma,\ell}(k)$ is a nonnegative combination of these orthonormal vectors, for \textbf{every} shape $k$. If $U_{\sigma,\ell}=\sum_h E_{\sigma,\ell,h}$, the coefficients of $U_{\sigma,\ell}$ dominate those of every $W_{\sigma,\ell}(k)/\|W_{\sigma,\ell}(k)\|$. On nonnegative $x$ in the positive case, and arbitrary $x$ in the signed case, the corresponding monomials are nonnegative. Equations (\ref{eq:21}) and (\ref{eq:22}) therefore give for each individual block

\begin{equation}\label{eq:27}
\langle U_{\sigma,\ell},\Phi_{p_\sigma\ell}(x)\rangle
\ge K_r^{-\ell}a^{p_\sigma\ell}\|V_{\sigma,\ell}(k)\|.
\end{equation}

Each monomial supported on one block occurs in the full expansion. Its degree is positive, so disjoint blocks cannot contribute the same monomial. Since mixed and outside terms contribute nonnegatively, we can sum (\ref{eq:27}) and use the triangle inequality to get

\begin{equation}\label{eq:28}
\langle U_{\sigma,\ell},\Phi_{p_\sigma\ell}(\theta)\rangle
\ge K_r^{-\ell}
\left\|\sum_i a_i^{p_\sigma\ell}V_{\sigma,\ell}(k_i)\right\|.
\end{equation}

Here the $a_i$ can be any lower bounds on the actual block means or root mean squares. This argument makes no probabilistic assumption about the signal blocks. The disjointness requirement prevents double counting the same monomial.

\subsection{One test for all profiles}\label{sec:5.4}

Define $U_\sigma$ in the direct sum of (\ref{eq:13}) by placing $2^{-\ell}U_{\sigma,\ell}$ in degree $p_\sigma\ell$ and zero in all unused degrees. Then

\begin{equation*}
\|U_\sigma\|^2\le M_r^2:=\sum_{\ell\ge1}4^{-\ell}(\ell^r+r\ell)<\infty .
\end{equation*}

Fix a list of shapes and write $p=p_\sigma$. For $b_i\ge0$ define
\[
 x_\ell(b)=\left\|\sum_i b_i^{p\ell} V_{\sigma,\ell}(k_i)\right\|,
 \qquad \sum_{\ell\ge1}x_\ell(b)^2=D_\sigma(b)
\]
by (\ref{eq:18}). Put $C_0=C_0(r)=2K_r\max\{1,M_r\}$. For positive signals alone Lemma~\ref{lemma3} permits $K_r=1$, consistent with the direct argument in Section~\ref{sec:3.3}. Whenever the block means or root mean squares dominate $C_0b_i$, summing (\ref{eq:28}) gives
\begin{equation}\label{eq:29}
\begin{aligned}
 \langle U_\sigma,\Phi(\theta)\rangle
 &\ge \sum_{\ell\ge1}
       \left(\frac{C_0^p}{2K_r}\right)^\ell x_\ell(b)\\
 &\ge \|U_\sigma\|\left(\sum_{\ell\ge1}x_\ell(b)^2\right)^{1/2}
 =\|U_\sigma\|\sqrt{D_\sigma(b)} .
\end{aligned}
\end{equation}
Indeed the base is at least $\max\{1,M_r\}$, the $x_\ell$ are nonnegative and the tensor pairing converges by Cauchy--Schwarz. The same vector controls every level, so the test can use all degrees at once.

\begin{proof}[Completion of the proof of Theorem~\ref{theorem1}]
\textbf{One family of compact boundaries.}
For $\omega>0$ let $A_{\sigma,\omega}$ be the union over legal lists of shapes and placements, and over $b_i\ge0$ with $D_\sigma(b)=\omega$, of signals having block means or root mean squares exactly $C_0b_i$, zero outside and the stipulated signs. The boundary is compact. Indeed $m\le|\Omega|$ gives finitely many lists and placements. Each diagonal term in (\ref{eq:5}) diverges with its own amplitude, so the prescribed mass or norm bounds every entry. All constraints are closed. Integrating (\ref{eq:29}) on this boundary and using (\ref{eq:13}) gives $\mathcal E(A_{\sigma,\omega})\ge1+\omega$.

\textbf{Calibration.} For any $c\ge1$, Jensen's inequality before minimization gives
\[
 \mathcal E(c A_{\sigma,\omega})\ge(1+\omega)^{c^2}.
\]
Calibrate the test of Theorem~\ref{theorem2} on $2cA_{\sigma,\omega}$. Each error there is at most $(1+\omega)^{-c^2/2}$. The two applications below use $\omega=1$ for confidence and $c=1$ for a risk bound at any level.

\textbf{Extension to the entire union.}
Monotonicity extends this guarantee from the boundary to stronger alternatives. For positive means the likelihood increases coordinatewise. For signed means, averaging a maximizing prior over coordinate sign flips preserves optimality by concavity and invariance of affinity. The resulting likelihood is a mixture of
$e^{-\|\theta\|^2/2}\prod_u\cosh(\theta_u Y_u)$
and is nondecreasing in each $|Y_u|$. For $v,t\ge0$, differentiation shows that $\Pr(|N(v,1)|\ge t)$ is nondecreasing in $v$. Independence gives the product stochastic order, so the rejection probability is nondecreasing in each $|\theta_u|$.

Take any profile and multiplier $t$ with $D_\sigma(t/(2cC_0);\mathcal P)\ge \omega$. By continuity on the ray through $(a_i)$ choose $b$ at level $\omega$ with $2cC_0b_i\le ta_i$. For a signal in (\ref{eq:3}), let $d_i$ be the actual block mean or root mean square. Set $\lambda_i=2cC_0 b_i/d_i\in[0,1]$ for $d_i>0$ and zero otherwise. The reduced signal
\[
 \widetilde\theta_u=\sum_i\lambda_i\theta_u\ind_{\{u\in B_i\}}
      \quad\text{belongs to }2cA_{\sigma,\omega}.
\]
We have $\widetilde\theta\le\theta$ in the positive case and $|\widetilde\theta|\le|\theta|$ in the signed case. Thus the same miss bound holds over this entire union.

For (\ref{eq:6}), take $\omega=1$, $b_i=t_\sigma(\mathcal P)a_i$ and $c=\sqrt{2\log_2(4/\epsilon)}$. Each error for each sign model is at most $\epsilon/4$. Reject if either test rejects. The null error is at most $\epsilon/2$ and the worst miss probability at most $\epsilon/4$.
\end{proof}

\textbf{Quantitative bounds.} Write $R_\sigma^*(t;\mathcal P)$ for the oracle infimum of the summed risk. With $A_r=2 C_0(r)$ and $\gamma_\sigma$ as in Section~\ref{sec:4}, we have, under any of the stated packing conditions,

\begin{equation}\label{eq:30}
\tfrac12\exp[-D_\sigma(\gamma_\sigma t;\mathcal P)]
\le R_\sigma^*(t;\mathcal P)
\le \min\{1,2(1+D_\sigma(t/A_r;\mathcal P))^{-1/2}\}.
\end{equation}

For the lower bound write $Q$ for the packing mixture and split its affinity integral at the decision of any test $\psi$ with summed risk $R$. Cauchy--Schwarz gives
\[
 E_0\sqrt{dQ/dP_0}
 \le \sqrt{P_0(\psi=1)}+\sqrt{Q(\psi=0)}
 \le\sqrt{2R}.
\]
H\"older bounds the affinity below by the inverse square root of the likelihood second moment. Apply (\ref{eq:17}). For the upper bound fix $\omega>0$ and take $c=1$ in the preceding construction. On $2A_{\sigma,\omega}$ the block means or root mean squares are exactly $2C_0b_i$. Applying (\ref{eq:29}) to $\theta/2$ gives Lemma~\ref{lemma1} with $\tau=\sqrt \omega$. Thus one test has risk at most $2/\sqrt{1+\omega}$ on the entire union satisfying $D_\sigma(t/A_r;\mathcal P)\ge \omega$. For the oracle set $\omega=D_\sigma(t/A_r;\mathcal P)$. The test that never rejects gives the additional bound one.

The upper bound needs no packing. Moreover, with $t\ge A_r t_\sigma$, taking $c=t/(A_r t_\sigma)$ in the boundary argument gives
\[
 R_\sigma^*(t;\mathcal P)
 \le 2\exp\!\left[-\frac{\log 2}{8 C_0(r)^2}
            \left(\frac{t}{t_\sigma}\right)^2\right].
\]
For any fixed ratio $t/t_\sigma\ge A_r$ the same rule guarantees this bound across all profiles of a given sign model.

\textbf{Uniform necessity of the confidence factor.}
Consider a single observed entry with one block and $a_1=1$. The critical amplitudes satisfy $t_+^2=\log 2$ and $t_\pm^2=\operatorname{arcosh}2$. In either class the positive shift $C t_\sigma$ is allowed, so the minimum summed error is at least $2\Phi_{\rm N}(-C t_\sigma/2)$, where $\Phi_{\rm N}$ is the standard normal distribution function. Thus a uniform multiplier must be of order at least $\sqrt{\log(1/\epsilon)}$ as $\epsilon\downarrow0$. For any fixed array order take all dimensions one, and for hypergraphs take $n=r$. 

Under the stated packings, vanishing risk requires $D_\sigma(\gamma_\sigma t;\mathcal P)\to\infty$, and $D_\sigma(t/A_r;\mathcal P)\to\infty$ suffices. In particular, increasing $t/t_\sigma$ to infinity drives the risk to zero. If $t/t_\sigma\to0$, (\ref{eq:17}) forces the risk to one for fixed $r$ and fixed $c_0$ in (\ref{pack:B}).

\section{Reading the threshold}\label{sec:6}

\subsection{A finite variational formula for arbitrary aspect ratios}\label{sec:6.1}

In the equal-shape array problem put $\lambda_a=k_a^2/n_a$. For $1\le h_a\le k_a$ integers define

\begin{equation*}
L_h=\sum_{a=1}^r h_a\log(h_a/\lambda_a)-2\log m,\qquad
q_h=\max\{\max_a h_a,L_h\}.
\end{equation*}

\begin{proposition}\label{proposition1} The scalar root in (\ref{eq:8}) satisfies

\begin{equation}\label{eq:31}
s_*\asymp_r
\min_{1\le h_a\le k_a}\frac{q_h\exp(L_h/q_h)}{\prod_a h_a}.
\end{equation}

In the matching regimes of Corollary~\ref{corollary1} the signed squared-amplitude rate is obtained by applying $s\mapsto s+\sqrt s$ to the right-hand side. The finite minimum in (\ref{eq:31}) covers all aspect ratios, since $q_h\ge\max_a h_a\ge1$ even when $L_h\le0$.
\end{proposition}

For any bounded nonnegative $H$ with positive mean, retaining one term of (\ref{eq:8}) or bounding its series by $\sum_{\ell\ge1}2^{-\ell}$ gives

\begin{equation}\label{eq:32}
\frac12 \inf_{\ell\ge1}\left(\frac{\ell!}{m^2 E H^\ell}\right)^{1/\ell}
\le s_*\le
\inf_{\ell\ge1}\left(\frac{\ell!}{m^2 E H^\ell}\right)^{1/\ell},
\end{equation}
where the infima run over integers. To obtain (\ref{eq:31}), count the distinct labels contributing to $E X^\ell$ on each axis. This gives $h_a$ on axis $a$ but a single common order $\ell$ to optimize. Details are in Supplement~S2.

\subsection{Equal cubes and complete hypergraphs}\label{sec:6.2}

\begin{proposition}\label{proposition2} Suppose $r\ge2$ is fixed. In an $n\times\cdots\times n$ array with side length $k$ in every block and mode, or a complete $r$-uniform hypergraph on $n$ vertices with blocks of $k$ vertices, set $\lambda=k^2/n$. In the hypergraph case $k\ge r$. Then the root in (\ref{eq:8}) satisfies

\begin{equation}\label{eq:33}
\boxed{\quad s_*\asymp_r
\min\left\{\log\left(1+\frac{1}{m^2\lambda^r}\right),
           \frac{\log(e n/k)}{k^{r-1}}\right\}.\quad}
\end{equation}

Under $mk\le n$ this gives matching adaptive and oracle rates by (\ref{eq:9}). For $r=2$ with $mk\le n$, both the multiple square and the multiple clique problems have positive squared-amplitude rate

\begin{equation}\label{eq:34}
\min\left\{\log\left(1+\frac{n^2}{m^2 k^4}\right),\ \frac{\log(e n/k)}k\right\}.
\end{equation}
\end{proposition}

The upper bounds follow from $e^{sH}-1\ge H(e^s-1)$ and the event of complete coincidence. For a matching lower bound, size-bias $H$ to preserve the small probability of intersection. If $E f(H^\sharp)=E[Hf(H)]/EH$, then

\begin{equation}\label{eq:35}
m^2 E(e^{sH}-1)\le m^2 s E H\,E e^{sH^\sharp}.
\end{equation}

Size bias forces one common label on each axis, leaving a hypergeometric count of additional labels. In a hypergraph it forces an entire edge. A union bound on the remaining counts gives the lower bound in (\ref{eq:33}) (Supplement~S2).

\textbf{Comparison on the same orbits.}
Choi, Patil and Rinaldo~\cite{CPR} study several planted cliques (Theorem~2), uniform hypercliques (Corollary~2), and the partite model (Remark~4 and Appendix~B.8.3). Their vertex count $m$, number of planted blocks $\gamma$ and order $t$ correspond to our $n,m,r$, respectively. For fixed sizes, flat positive means and zero outside, their permutation laws are exactly our vertex-disjoint packing prior and, in the partite case, the axis-disjoint cube prior. On each of these transitive orbits the optimum summed risk against the uniform mixture equals the minimax summed risk on the orbit. Indeed, invariance makes the miss probability of the mixture likelihood test constant on the orbit. Every test has worst miss probability at least its orbit average. In particular, the vanishing-risk bounds of Section~\ref{sec:5.4} apply to the uniform mixture of flat positive vertex-disjoint hypercliques. The test in Theorem~\ref{theorem1} also controls placements outside this orbit. With random sizes as in \cite{CPR}, a mixture may span several orbits.

Their strong-detection thresholds for $k$ of positive polynomial order distinguish polynomial factors. To compare squared amplitudes let $z=m^2k^{2r}/n^r$. If $m^2 k^{r+1}/n^r$ grows polynomially, $z$ diverges and (\ref{eq:33}) gives $s_*\asymp_r n^r/(m^2k^{2r})$ by $\log(1+1/z)\sim1/z$. If that ratio decays polynomially, the smaller term is the second one, giving
\[
 s_*\asymp_r k^{1-r}\log(en/k).
\]
Indeed, for $z\ge1$ the first branch is of order $1/z$ and for $z<1$ it is bounded below by $\log 2$. Thus both polynomial powers agree with \cite{CPR}. At $r=2$, $m=1$ and $k=n^{1/3}$ along cubes, the fixed-error squared amplitude is of order $n^{-1/3}\log n$. The polynomial exponent alone misses this logarithmic factor in the fixed-error rate.

\textbf{Finite sizes.} A sharper expression retains the exact block volume $v$ and the number $J_{\rm block}$ of admissible individual blocks. With $N=|\Omega|$, put
\begin{equation*}
B_{\rm fin}=\min\left\{\log(1+N/(m^2v^2)),\ v^{-1}\log(1+J_{\rm block}/m^2)\right\}.
\end{equation*}
Then $s_*\le B_{\rm fin}\le C_r s_*$. The first inequality follows from $EH=v^2/N$ and the probability $1/J_{\rm block}$ of full coincidence. The second follows from (\ref{eq:33}), $v\asymp_r k^r$ and $\log(1+J_{\rm block}/m^2)\lesssim_r k\log(e n/k)$. This avoids approximating $\binom kr$ by $k^r$ for small hypergraphs.

\begin{table}[t]
\caption{Positive squared amplitudes up to constants. The two ratios compare the sufficient squared amplitudes of the global sum and the single-block Bonferroni scan with the optimum.}
\label{tab:rates}
\centering
\small
\begin{tabular*}{\linewidth}{@{}l@{\extracolsep{\fill}}lccc@{}}
\hline
Geometry & Regime & Optimum & Global ratio & Scan ratio\\
\hline
Rectangle \cite{KC} & $m=1$, any aspect ratio & $s_*$ & $N/(v^2s_*)$ & $J_0/(vs_*)$\\
Cubes \cite{BI,LZ} & Fixed $r$, $mk\le n$ & $S$ & $N/(m^2v^2 S)$ & $J_0/(v S)$\\
Hypercliques \cite{CPR} & $k\ge r$, $mk\le n$ & $S$ & $N/(m^2v^2 S)$ & $J_0/(v S)$\\
Sparse means & $v=1$, $m\le N$ & $s_{\rm sparse}$ & $N/(m^2 s_{\rm sparse})$ & $\log(eN)/s_{\rm sparse}$\\
Thin blocks (\ref{eq:36}) & Shape $(1,\sqrt n)$ & $B_0$ & $(\log n)^2/B_0$ & $\log n/B_0$\\
\hline
\end{tabular*}
\par\smallskip
\begin{minipage}{\linewidth}
\small
Here $N$ is the number of observations, $m$ the number of blocks, $v$ their common volume and $J_0=\log(eJ_{\rm block})$ with $J_{\rm block}$ possible placements of one block. For a rectangle $s_*$ solves (\ref{eq:1}). For cubes of side $k$ and hypercliques on $k$ vertices, $S=\min\{\log(1+n^r/(m^2k^{2r})),\,k^{1-r}\log(en/k)\}$.
For sparse means $s_{\rm sparse}=\log(1+N/m^2)$. For thin blocks in an $n\times n$ array, $n$ is a square, $m=\lfloor\sqrt n/\log n\rfloor$ and $B_0=\log\log\log n$.
\end{minipage}
\end{table}

The ratios in Table~\ref{tab:rates} follow because the standardized global sum has mean at least $mv\mu/\sqrt N$, and at least one of the $J_{\rm block}$ standardized block sums has mean at least $\sqrt v\,\mu$.

\subsection{Three checks and an unbalanced example}\label{sec:6.3}

\begin{itemize}
\item \textbf{Unstructured coordinates.} Single-entry blocks in $N$ coordinates have $H$ Bernoulli with parameter $1/N$. Formula (\ref{eq:8}) gives $s_*=\log(1+N/m^2)$. In the signed model $m\mu_{\pm,*}^2\asymp m\log(1+\sqrt N/m)$, the squared testing radius for sparse means in Collier, Comminges and Tsybakov~\cite[Theorem~12, arXiv version]{CCT}. The same rate extends to arbitrary means outside the selected coordinates in our signed model. A formula omitting the square root in (\ref{eq:9}) would fail in the dense regime.
\item \textbf{One full block.} For $m=1$, $H=N$ deterministically. The positive mean scale is $N^{-1/2}$. Allowing signs cancels the linear contribution to the overlap equation, raising the root mean square scale to $N^{-1/4}$ and giving total squared energy of order $\sqrt N$.
\item \textbf{Several square blocks.} At $n=k^3$, increasing the count from one square to $m=k^2$ squares reduces the order of $s_*$ from $(\log k)/k$ to $k^{-2}$ by (\ref{eq:34}). The test uses no count information.
\end{itemize}

\textbf{An unbalanced example with a third iterated logarithm.} Let $n$ be a square. In an $n\times n$ array take shape $(1,\sqrt n)$ and $m=\lfloor\sqrt n/\log n\rfloor$. The overlap is the product of a Bernoulli row indicator with success probability $1/n$ and an independent column count $X\sim\mathrm{Hyp}(n,\sqrt n,\sqrt n)$. For $\Lambda_n=\log(n/m^2)\to\infty$, the root satisfies

\begin{equation}\label{eq:36}
E e^{s_* X}-1=n/m^2=e^{\Lambda_n},\qquad s_*=\log \Lambda_n+o(1).
\end{equation}

In fact, with $w=e^s-1$,

\begin{equation*}
E e^{s X}=\sum_{h=0}^{\sqrt n}\frac{w^h}{h!}\frac{(\sqrt n)_h^2}{(n)_h}\le e^w.
\end{equation*}

The ratio of falling factorials is at most one because $(\sqrt n-j)^2\le n-j$ on the relevant range. It is $1+o(1)$ uniformly for $h\le4\Lambda_n$ by summing the logarithms, since $\Lambda_n^2/\sqrt n\to0$. At $w=2\Lambda_n$ the partial sum through $\lfloor4\Lambda_n\rfloor$ is $(1-o(1))e^{2\Lambda_n}$ by a Poisson tail bound. Consequently $w_*=e^{s_*}-1$ lies between $\Lambda_n$ and $2\Lambda_n$. Uniformly in this range a Poisson variable of mean $w_*$ exceeds $4\Lambda_n$ with probability $o(1)$ by the same upper-tail bound. Hence $1+e^{\Lambda_n}=(1+o(1))e^{w_*}$, or $w_*=\Lambda_n+o(1)$. Applying the constant-factor comparison to this root gives minimax squared amplitude of order $\log\log\log n$, even with unknown count and shape. For comparison, the sufficient bounds from the global sum and a Bonferroni scan of individual rectangles are of orders $(\log n)^2$ and $\log n$, respectively.

\subsection{Detection by combining blocks of distinct shapes}\label{sec:6.4}

To isolate the contribution of overlaps between different shapes, we remove blocks and recompute the threshold without rescaling those that remain. We give the test the retained profile in the lower bound, so any increase measures the cost of discarding signal.

As in Section~\ref{sec:6.3} let $n$ be a perfect square and $m=\lfloor\sqrt n/\log n\rfloor$. Put $b=\sqrt n$, and for $1\le i\le m$ take the positive profile
\[
 k_i=(1,k'_i),\qquad k'_i=\lfloor b\,i/m\rfloor,\qquad a_i=i/m .
\]
All widths are distinct for large $n$, and $\sum_i k'_i\le mb\le n$, so (\ref{eq:2}) holds. For nonempty $I\subseteq[m]$ let $s_I=t_+(\mathcal P_I)^2$, retaining the original weights and ambient dimensions. For any fixed $0<\eta<1$,
\[
 \boxed{\quad s_{[m]}=\log\Lambda_n+o(1),\qquad
 \min_{1\le |I|\le m^{1-\eta}}s_I=\log\log n+O_\eta(1).\quad}
\]
Theorem~\ref{theorem1} converts these estimates for the roots into orders $\log\log\log n$ and $\log\log n$ for the fixed-error minimax squared multipliers.

Indeed row coincidence has probability $1/n$. With $w=e^s-1$, the column factorial expansion gives $D_+(\sqrt s;\mathcal P_I)\le |I|^2 e^w/n$. For the full list it suffices to retain pairs with $i/m,j/m\ge1-\Lambda_n^{-2}$ to obtain a matching root. Supplement~S2 gives the details.

At the full root the diagonal terms sum to at most $me^w/n\le e^{\sqrt{\Lambda_n}}/m=o(1)$. Thus distinct block pairs account for $1-o(1)$ of (\ref{eq:5}). The effect can also be seen at a common signal strength. At $t^2=(\log\Lambda_n)^2$, the full risk tends to zero by Section~\ref{sec:5.4}. For every indicated subprofile, $D_+(\gamma_+t;\mathcal P_I)\le n^{-\eta+o(1)}$, since $e^{\gamma_+^2t^2}=o(\log n)$ for fixed $\gamma_+$. The packing mixture in (\ref{eq:17}) therefore forces the oracle risk to tend to one uniformly over these subprofiles.

\section{An exact risk curve for growing collections}\label{sec:window}

Consider first $m$ positive $k\times k$ squares in an $n\times n$ matrix, with common in-block mean at least $\mu$. Put $J=\binom nk^2$ and let $u$ solve $J\bar\Phi_{\rm N}(u)=1$, where $\bar\Phi_{\rm N}=1-\Phi_{\rm N}$ is the standard normal upper tail. For $m=n^{o(1)}$ and $k\le n^{c}$ with a sufficiently small absolute $c>0$, we will show that the optimal summed risk is
\[
 \Phi_{\rm N}(u-k\mu)^m+o(1).
\]
A small change in the tail probability of a single block can accumulate over $m$ factors. We therefore use exact normal quantiles and give the scan public bounds on sizes and counts.

\subsection{Admissible sizes and risk}\label{sec:7.1}

Fix $r\ge2$ and a menu of shapes and sign models. All array dimensions equal $n$, or the hypergraph has $n$ vertices. Supplement~S5 treats unequal dimensions. Throughout this section and S5, $M$ bounds the block count, $K$ is the largest allowed side length or vertex count, and $B$ measures imbalance. Put $\ell_n=\log n$ and $\ell_M=\log(eM)$. For arrays let
\[
 B=\max_{k}\frac{\sum_j k_j}{\sum_j k_j-\max_j k_j},
\]
and set $B=1$ for hypergraphs. We impose
\begin{equation}\label{eq:37}
 B^2\log(eK)\le c_r\ell_n,\qquad B^2\ell_M=o(\ell_n),
 \qquad c_r=\frac{1}{1000(r+4)} .
\end{equation}
To see why imbalance matters, take two $1\times K$ rectangles sharing a row and $j<K$ columns. Their intersection uses $1+j$ labels and a fraction $j/K$ of the entries. The difference $(1+j)-(1+K)j/K$ can shrink to $1/K$. It measures how much the rarity of a shared subblock offsets the inflation of the likelihood on it (Supplement~S5.4).

For positive squares, (\ref{eq:37}) permits $\log(eK)\le(\log n)/24000$ and $\log M=o(\log n)$. The menu consisting of a single $1\times K$ shape gives $B=K+1$. For each shape let $J_k$ count all single-block placements and put $u_k=\bar\Phi_{\rm N}^{-1}(1/J_k)$. For shapes allowed in the signed model with $v(k)>1$, impose also
\begin{equation}\label{eq:38}
 \sqrt{\ell_M}\max_{k}\frac{v(k)\log(e+u_k^2/v(k))}{u_k}=o(1),
\end{equation}
with empty maximum zero. The extra restriction controls the increase in threshold when the scan uses the norm of a signed block. For example, for signed cubes it suffices that $K^{2r-1}(\log\log n)^2\log(eM)=o(\log n)$. Singletons of either sign only need (\ref{eq:37}).

Use the relative amplitudes $a_i$ in (\ref{eq:3}) and set $\tau_i=\sqrt{v_i}a_i$. Thus $t\tau_i$ is the normalized signal at multiplier $t$. Let $\mathcal C_n$ be the union at $t=1$ over any nonempty compact family of profiles and sign models from this menu, with $1\le m\le M$. The discrete choices have the discrete topology. Let $A_n$ be the corresponding compact union with equality on each block and zero outside. Write
\[
 b_n(t)=\max_{\rm profiles}\prod_{i=1}^m\Phi_{\rm N}(u_{k_i}-t \tau_i) .
\]

For a fixed profile the product is the probability that independent standard normals shifted by $t\tau_i$ all fall below their respective $u_{k_i}$. The true blocks have independent scores because they are disjoint. To recover the same risk after scanning, we must account for the dependence among all the other placements.

\begin{theorem}[Adaptive risk in the critical window]\label{theorem3}
Fix any sequence of menus, with bounds $M,K$ allowed to depend on $n$, satisfying (\ref{eq:37}) and, where applicable, (\ref{eq:38}). Uniformly over all nonempty compact profile families on each menu and all $t>0$,
\begin{equation}\label{eq:39}
 \inf_\phi R(\phi,t\mathcal C_n)=b_n(t)+o(1),
 \qquad \mathsf{Aff}(tA_n)^2=b_n(t)+o(1).
\end{equation}
One scan depending only on the allowed shapes and signs, ambient dimensions and $M$ attains the risk up to $o(1)$ simultaneously for all $t>0$. For one profile with $\tau_i=u_{k_i}+x_i$, the risk at $t=1$ is $\prod_i\Phi_{\rm N}(-x_i)+o(1)$.
\end{theorem}

For a single profile at the center $x_i=0$ and fixed $m$ the limit is $2^{-m}$. For a single square or cube of fixed size this recovers the limit of Goswami and Mukherjee~\cite[Theorems~2.6 and~2.7(3)]{GM}, since the centerings agree to $o(1)$. For $m\to\infty$, let $z_m=\bar\Phi_{\rm N}^{-1}(1/m)$. Taking $x_i=-z_m+x/z_m$ gives the nondegenerate limit $\exp(-e^x)$ by the normal tail ratio. This holds even when the shapes differ.

\begin{proof}
\textbf{Upper bound.}
For each candidate of shape $k$, scan the sum divided by $\sqrt{v(k)}$ for nonnegative means and the Euclidean norm for signed means. Supplement~S5 gives thresholds $u_k+\delta_k$ with null error $o(1)$ and $\max_k\delta_k\sqrt{\ell_M}=o(1)$. Bound each norm below by the projection onto its mean direction (any unit vector for zero mean). On the true disjoint blocks the sums or projections are independent unit-variance Gaussians with means at least $t\tau_i$, regardless of the permitted outside means. The threshold increments change the product of normal probabilities by $o(1)$ (S5), giving the risk bound. Splitting the affinity at the scan decision gives the same bound for its square up to $o(1)$.

\textbf{Lower bound.}
If $b_n(t)\to0$, nonnegativity gives both lower bounds. Thus any violating subsequence would have a further subsequence with $b_n(t)$ bounded away from zero. Choose a maximizing profile along it. Flat nonnegative signals with block means $ta_i$ and zero elsewhere attain equality in (\ref{eq:3}) for either sign model. Dividing the labels into $m$ separate pools could shift the critical level. We therefore draw the placements independently on the full ambient set and condition on coordinate disjointness. Let $L_*$ be this legal mixture likelihood. We show $L_*\ge b_n(t)-o_{P_0}(1)$, meaning that $(b_n(t)-L_*)_+$ converges to zero in null probability.

For a candidate support $D$ of shape $k_i$, write $Z_D$ for its standardized sum and $a=t \tau_i$. We first truncate the single-block likelihood $e^{a Z_D-a^2/2}$ at $Z_D\le u_{k_i}$. A large score on a shared subblock $\emptyset\ne E\subsetneq D$ can inflate the likelihoods of both candidates. For $\rho=|E|/|D|$, the residual $Z_E-\sqrt\rho\,Z_D$ under a flat shift on $D$ is centered, independent of $Z_D$ and has variance $1-\rho$. Truncating it in units of $\sqrt{1-\rho}$ controls the excess over the predicted score even for nearly coincident blocks (Supplement~S5). Let $f_{iD}$ denote the retained likelihood and $V_i$ its average over all placements of this shape. With $p_i=\Phi_{\rm N}(u_{k_i}-t \tau_i)$, the estimates proved there are
\begin{equation}\label{eq:40}
 \sum_i E_0|V_i-p_i|=o(1),\qquad
 \sum_{i<j}E_0 E_{D,D'}[f_{iD}f_{jD'}\ind_{\{D\cap D'\ne\emptyset\}}]=o(1),
\end{equation}
where $D,D'$ are independent uniform candidates of the indicated shapes. For identical supports the estimate in S5.5 uses both normal tail factors in the truncated second moment.

The relevant collision probabilities now depend on the observations. Indeed, a rare intersection could carry most of the likelihood weight. Given the data, sample placement $i$ independently with probabilities proportional to $f_{iD}$, using any convention if $V_i=0$. The conditioning denominator is at most one, so
\[
 L_*\ge \Big(\prod_i V_i\Big)
    \Pr\{\text{no sampled supports intersect}\mid Y\}.
\]
Indeed, on disjoint supports the joint likelihood is exactly the product of the individual likelihoods. Since $\prod_i p_i=b_n(t)$ stays bounded away from zero, every $p_i$ does too. By (\ref{eq:40}) the same holds with high probability for all $V_i$, and $\sum_i|\log V_i-\log p_i|=o_{P_0}(1)$. Each conditional collision probability has denominator $V_iV_j$. The second bound in (\ref{eq:40}), Markov's inequality and a union bound make the conditional probability of any collision $o_{P_0}(1)$. This proves the claimed lower bound without independence of the $V_i$.

Taking expectations of the bounded overlap $\min(1,L_*)$ and bounding $\sqrt{L_*}$ from below on the same high-probability event gives $E_0\min(1,L_*)\ge b_n(t)-o(1)$ and $(E_0\sqrt{L_*})^2\ge b_n(t)-o(1)$. These bound the minimax risk and optimized squared affinity from below uniformly over the normalized amplitudes.
\end{proof}

\textbf{How far can the count grow?}
Even the singleton menu shows why a positive polynomial envelope cannot replace $M=n^{o(1)}$ uniformly for bounded $B$. For $m=\lfloor(n^2)^\beta\rfloor$ positive singletons, $0<\beta\le1/64$, full packing holds. Yet for any sufficiently negative fixed $x$ depending on $\beta$, the limit inferior of the optimal risk exceeds $\exp(-e^x)$ at the preceding centering (Supplement~S6).

\subsection{The cost of halving the amplitude}\label{sec:7.2}

Two profiles can have the same limiting risk at full amplitude yet respond differently to a small attenuation. To distinguish them we track where the slack in the left inequality of (\ref{eq:10}) accumulates as the R\'enyi order varies. For compact nonempty $A$ put $Q_{\pi,t}=\int N(tu,I)\,d\pi(u)$. With $D_q$ denoting R\'enyi divergence of order $q$ and relative entropy at one, define
\[
 F_A(q)=\min_{\pi\text{ on }A}D_q(Q_{\pi,(2q)^{-1/2}}\|P_0),\qquad
 \mathsf{d}_A(q)=-F_A'(q).
\]
The endpoints are $F_A(1/2)=-2\log\mathsf{Aff}(A)$ and $F_A(2)=\log\mathcal E(A/2)$. Thus
\begin{equation}\label{eq:41}
 \underbrace{-2\log\mathsf{Aff}(A)-\log\mathcal E(A/2)}_{\text{loss in (\ref{eq:10})}}
 =\int_{1/2}^{2}\mathsf{d}_A(q)\,dq,\qquad
 \mathsf{d}_A(q)\ge0.
\end{equation}
For $q\ne1$, let $\pi$ minimize at this order, $P_u=N(u/\sqrt{2q},I)$, and $L=\int(dP_u/dP_0)\,d\pi(u)$. Put $dR_u=L^{q-1}\,dP_u/E_0 L^q$. Optimality makes $R_u$ a probability for $\pi$-almost every $u$. With $I$ denoting relative Fisher information,
\[
 \mathsf{d}_A(q)=\frac1{(q-1)^2}
 \int\!\left[\tfrac12 I(R_u\|P_u)-D_1(R_u\|P_u)\right]d\pi(u).
\]
Thus the classical Gaussian logarithmic Sobolev inequality~\cite[Eq.~(1)]{ELS} applies separately to each component. Supplement~S4 justifies differentiation of the optimum and gives the continuous limit at one as an average Gaussian Poincar\'e deficit.

\begin{corollary}[Risk under attenuation]\label{corollary4}
Suppose the assumptions of Theorem~\ref{theorem3} hold and $b_n(1)$ stays bounded away from zero. Let $R_n(t)=\inf_\phi R(\phi,t\mathcal C_n)$ and $t_q=(2q)^{-1/2}$. Uniformly on $1/2\le q\le2$,
\begin{equation}\label{eq:42}
 \int_{1/2}^q\mathsf{d}_{A_n}(z)\,dz
 =\log\frac{R_n(t_q)}{R_n(1)}+o(1),\qquad
 \mathcal E(A_n/2)=1+o(1).
\end{equation}
\end{corollary}

\begin{proof}
For $1/2\le q\le2/3$ the mixture in the proof of Theorem~\ref{theorem3} satisfies $L_*\ge b_n(t_q)-o_{P_0}(1)$, so $E_0 L_*^q\ge b_n(t_q)^q-o(1)$. For every other boundary mixture with likelihood $\widetilde L$, split its power integral at the scan rejection event $D$. H\"older gives
\[
 E_0\widetilde L^q\le P_0(D)^{1-q}+
 \big(E_0[\widetilde L\ind_{D^c}]\big)^q\le b_n(t_q)^q+o(1).
\]
Maximize the integral to minimize divergence. As $b_n(t_q)\ge b_n(1)\ge c>0$, taking logarithms yields $F_{A_n}(q)=-q\log b_n(t_q)/(1-q)+o(1)$ uniformly on $[1/2,2/3]$.

Choose a profile $\mathcal P_n^*$ with $m_*$ blocks attaining $b_n(1)$. Each factor is at least $c$, so $\tau_i\le u_{k_i}+O(1)$ on this profile. For any fixed $\eta>0$, if $q\ge1/2+\eta$ then $u_{k_i}-t_q\tau_i\ge c_\eta\sqrt{\ell_n}$ eventually, uniformly in $i$, since $\min_k u_k\gtrsim\sqrt{\ell_n}$. Evaluating the attenuated objective at this same profile gives
\[
 1\ge b_n(t_q)\ge\prod_{i=1}^{m_*}\Phi_{\rm N}(u_{k_i}-t_q\tau_i)
 \ge 1-M\bar\Phi_{\rm N}(c_\eta\sqrt{\ell_n})=1-o(1)
\]
by $\log M=o(\ell_n)$. On $[1/2,1/2+\eta]$ with $\eta\le1/6$, the absolute error from replacing $q/(1-q)$ by one is at most $6\eta|\log c|$. Letting $\eta\downarrow0$ gives uniformity on $[1/2,2/3]$. For $q\ge2/3$, (\ref{eq:41}) gives $0\le F_{A_n}(q)\le F_{A_n}(2/3)=o(1)$, and the same profile bound gives $b_n(t_q)=1-o(1)$. By (\ref{eq:39}), $F_{A_n}(q)=-\log R_n(t_q)+o(1)$ throughout, proving (\ref{eq:42}).
\end{proof}

\textbf{Many weak blocks.} At zero offsets with fixed $m$, (\ref{eq:41}) tends to $m\log2$. For a growing list put $y_i=u_{k_i}-\tau_i$. Assume $\min_i y_i\to\infty$ and, for some $H_n\to\infty$, the finite measures
\[
 \nu_n=\sum_i\bar\Phi_{\rm N}(y_i)\,\delta_{y_i \tau_i/H_n}
 \quad\text{converge weakly to }\nu\text{ on }[0,\infty)
\]
with finite total mass, using bounded continuous test functions. Then for $s\ge0$ and $q_n=1/2+s/H_n$,
\begin{equation}\label{eq:43}
 -\log R_n(t_{q_n})\ \longrightarrow\ \int e^{-s z}\,d\nu(z),
 \qquad
 \int_{1/2}^{q_n}\mathsf{d}_{A_n}(q)\,dq
 \ \longrightarrow\ \int(1-e^{-s z})\,d\nu(z).
\end{equation}
Indeed $1-t_{q_n}=s/H_n+O(H_n^{-2})$. On bounded sets of $z_i=y_i \tau_i/H_n$, the normal tail ratio at $y_i+(1-t_{q_n})\tau_i$ relative to $y_i$ is $e^{-s z_i}+o(1)$ uniformly by Mills' bounds. The ratio is at most one elsewhere, so tightness controls the remainder. Since the largest individual tail tends to zero, the negative log of the product differs from the sum of tails by $o(1)$. Apply (\ref{eq:39}) and (\ref{eq:42}).

For equal shapes and $y_i=z_m-x/z_m$ as above, take $H_n=z_m u_k$. Then $\nu=e^x\delta_1$ since $z_m/u_k\to0$. The limiting risk after attenuation is $\exp(-e^{x-s})$ and the fraction of total deficit accumulated by order $q_n$ tends to $1-e^{-s}$. For heterogeneous shapes the family of limiting risks identifies $\nu$ by uniqueness of Laplace transforms.

For example, in an $n\times n$ array take $m\to\infty$, $\log m=o(\log n)$ and $y_i=z_m$. Replacing singletons by $2\times2$ squares preserves the limiting risk $e^{-1}$ at full amplitude. On the common scale $H_n=z_m\sqrt{4\log n}$ this change moves the limiting point mass from $1$ to $\sqrt2$, giving the steeper attenuation curve $\exp(-e^{-\sqrt2s})$ in place of $\exp(-e^{-s})$.

\section{Computation, discussion, and open problems}\label{sec:8}
Let $D_{\sigma,\ell}(t)$ denote term $\ell$ in (\ref{eq:18}) at amplitudes $ta_i$ and put $D_{\sigma,\le d}=\sum_{\ell=1}^d D_{\sigma,\ell}$. Since $E H_{ij}=v_i v_j/N$, the leading terms are
\[
 D_{+,1}(t)=\frac{t^2}{N}\Big(\sum_i a_i v_i\Big)^2,\qquad
 D_{\pm,1}(t)=\frac{t^4}{2N}\Big(\sum_i a_i^2 v_i\Big)^2 .
\]

If either term is large, a sum or sum of squares is effective. In dense planted graphs Yu, Zadik and Zhang~\cite[Theorem~3.1]{YZZ} show that when the optimal advantage at bounded degree $D$ diverges, the signed edge or signed $D$-star count with larger advantage achieves strong separation. For Gaussian blocks we ask when a bounded number of terms already suffices at fixed error.

\begin{proposition}[Reduction to the first term]\label{proposition3}
Set $\Delta_\sigma=D_{\sigma,1}(t_\sigma)$. For every integer $d\ge1$ and $\beta\ge1$,
\[
 D_{\sigma,\le d}(\beta t_\sigma)
 \le 2(2\beta^2)^{p_\sigma d}\sqrt{\Delta_\sigma}.
\]
For fixed $d$ and $\kappa>0$, a single deterministic $O(N)$ test attains summed risk at most $\epsilon$ on the union in (\ref{eq:6}) restricted to profiles with $D_{\sigma,\le d}(t_\sigma)\ge\kappa$, using a multiplier $O_{d,\kappa}(\sqrt{\log(1/\epsilon)})$. Neither assertion requires packing.
\end{proposition}

Supplement~S3 proves the claim by interpolating order $\ell$ between orders one and $2\ell-1$ via Cauchy--Schwarz.

\textbf{Constructing the test.}
Solving (\ref{eq:5}) gives the detection scale for a specified profile. Constructing the adaptive likelihood test requires optimization over priors on the full boundary. Supplement~S3 avoids this step by evaluating moment polynomials at $Y+iG'$ for independent standard Gaussian noise $G'$. Gaussian thinning gives independent votes at reduced amplitude. The degrees can grow with $N$, and derandomization requires integration. A countable version also yields the rate for general compact shift sets.

For a uniformly placed positive cell with $a_1=1$, $t_+^2=\log(1+N)$ and $\Delta_+=\log(1+N)/N$. At any fixed multiple of $t_+$ the nonconstant Hermite projection of the mixture likelihood through degree $o(\log N)$ vanishes in $L^2(P_0)$. Supplement~S3 derives this using the Hermite expansion in \cite{KWB} and identifies the packing priors for which the argument extends. Yet thresholding the largest entry takes $O(N)$ operations and attains the singleton rate.

\textbf{Overloaded packings.}
In Section~\ref{sec:6.4} the marginal overlap calculation captures the contribution of distinct pairs. To obtain the matching lower bound we control simultaneous intersections, which can be frequent when blocks share rows (Remark~\ref{remark2}). When labels are scarce, could forced reuse lower the minimax threshold below the order of $t_\sigma(\mathcal P)$?

\textbf{Wider critical windows.}
What replaces the product risk for polynomial counts such as those in Supplement~S6? For elongated rectangles we would also like to know how far the restriction on aspect ratios in Section~\ref{sec:7.1} can be relaxed by a sharper treatment of intersections.

\textbf{Efficient detection.}
Can pooling heterogeneous blocks require more computation than achieving the optimal rate on each shape separately? The singleton example shows why a lower bound beyond Proposition~\ref{proposition3} must address procedures that succeed despite vanishing low-degree moments.

\textbf{Other models.}
If the noise scale were unknown, signal energy spread across blocks could bias a variance estimate based on the whole array. Extending the argument beyond Gaussian noise calls for a replacement for Theorem~\ref{theorem2}. Allowing $r$ to grow would also bring the order dependence of the packing and moment bounds into the rate.

\begin{acks}[Correspondence]
Zhiru Zheng is the corresponding author.
\end{acks}

\begin{supplement}
\stitle{Supplement to Adaptive minimax detection of heterogeneous Gaussian blocks.}
\sdescription{Additional proofs, test constructions, sharp scan bounds and a counterexample for polynomial block counts.}
\end{supplement}

\section*{Statement on AI use}
We used generative AI tools, including OpenAI Codex, to search the literature, refine mathematical statements, and draft and edit the paper and its supplement. AI assisted in developing, drafting and checking parts of the proofs, including the Gaussian comparison in Theorem~\ref{theorem2} and the overlap bounds used in Theorem~\ref{theorem3}. We also used AI to explore counterexamples and write code for internal numerical checks. We independently checked the underlying arguments, calculations and references and take full responsibility for the paper and its supplement.

\end{document}


\begin{frontmatter}
\pdfsubject{Statistics Theory - Supplement}
\title{Supplement to Adaptive minimax detection of heterogeneous Gaussian blocks}
\runtitle{Supplement to adaptive Gaussian block detection}
\begin{aug}
\author[A]{\fnms{Zhiru}~\snm{Zheng}\ead[label=e1]{allen1ever@sjtu.edu.cn}}
\author[B]{\fnms{Yangdi}~\snm{Wang}}
\address[A]{School of Physics and Astronomy, Shanghai Jiao Tong University\printead[presep={,\ }]{e1}}
\address[B]{School of Business and Management, Shanghai International Studies University}
\end{aug}
\runauthor{Z. Zheng and Y. Wang}
\begin{abstract}
Sections \ref{supp:1}--\ref{supp:3} prove the Gaussian comparison and the overlap estimates and construct the tests. Sections \ref{supp:4}--\ref{supp:6} derive the deficit formula, analyze the scan for growing block counts and give a counterexample for polynomial counts. Section, equation and result numbers without an S refer to the main paper. Bracketed citations use the bibliography of this supplement.
\end{abstract}
\end{frontmatter}

\section{Priors, closure and posterior overlap}\label{supp:1}

\textbf{Rotation proof of (10).}
Let $\theta,\theta'$ be independent draws from $\pi$ on $A$. Use the notation of Theorem~2, in particular $a_\pi=E_0\sqrt{L_\pi}$, $h_\pi(u)=E_0(\ell_u/\sqrt{L_\pi})$ and $d\pi^\sharp=(h_\pi/a_\pi)d\pi$. To see how the weights $h_\pi$ arise, we evaluate the same Gaussian integral in two orders.
Draw independent standard Gaussian vectors $W,Z$, independently of the shifts. Set $X=(W+Z)/\sqrt2$, $Y'=(W-Z)/\sqrt2$ and write
\[
 R=\ell_\theta(X)\ell_{\theta'}(Y'),\quad
 D=L_\pi(X)L_\pi(Y'),\quad
 M(W)=\int\ell_{u/\sqrt2}(W)\,d\pi(u).
\]
Since averaging $R$ over the shifts gives $D$ for each $W,Z$, we have $E[R/D\mid W]=1$. If we integrate out $Z$ first with the shifts fixed at $u,v$, we obtain
\[
 e^{u^\top v/2} E_Z[\ell_u(X)\ell_v(Y')]
 =e^{u^\top v/2}\ell_{(u+v)/\sqrt2}(W)
 =\ell_{u/\sqrt2}(W)\ell_{v/\sqrt2}(W).
\]
Hence $E[e^{\theta^\top\theta'/2}R\mid W]=M(W)^2$. Conditional Cauchy--Schwarz applied to the square roots of the two nonnegative integrands gives
\[
 E\!\left[\left.e^{\theta^\top\theta'/4}R/\sqrt D\,\right|W\right]\le M(W).
\]
On integrating over $W$, we get $EM(W)=1$ on the right. On the left, $X$ and $Y'$ are now \emph{unconditionally} independent. Each Gaussian integral therefore contributes one factor of $h_\pi$, giving
\[
 \begin{aligned}
 1&\ge E_{\pi\otimes\pi}
    [e^{\theta^\top\theta'/4}h_\pi(\theta)h_\pi(\theta')]\\
  &=a_\pi^2 E_{\pi^\sharp\otimes\pi^\sharp} e^{\theta^\top\theta'/4}
    \ge a_\pi^2 \mathcal E(A/2).
 \end{aligned}
\]
At a maximizing prior, (11) gives $h_\pi=a_\pi$ almost surely, so $\pi^\sharp=\pi$.

Equality on the left in (10) holds exactly when the projection of zero onto $\operatorname{conv} A$ belongs to $A$. Indeed, equality for a maximizing prior forces equality in the conditional Cauchy--Schwarz step. Its two squared factors have conditional expectations $1$ and $M(W)^2$, so
$D e^{\theta^\top\theta'/2}=M(W)^2$ almost surely. Since $D$ and $M(W)$ depend only on the Gaussian draws, independence forces $\theta^\top\theta'$ to be constant. Its variance is $\tr(\Sigma^2)+2\mu^\top\Sigma\mu$ for prior mean $\mu$ and covariance $\Sigma$, hence the prior is a point mass at some $v\in A$. By (11), $v^\top u\ge\|v\|^2$ for all $u\in A$, which characterizes the projection. Conversely, at such a $v$ the point mass maximizes affinity by concavity and (11), and Jensen gives $E e^{\theta^\top\theta'/4}\ge e^{\|E\theta\|^2/4}\ge e^{\|v\|^2/4}$ for every prior, with equality at that mass.

\textbf{Attainment in Corollary 3.}
To obtain a deterministic test at the smallest feasible radius, we first pass to $\overline T$. Every test has continuous power in the shift, so taking the closure preserves its worst-case power. At fixed $t>0$ minimize the optimal mixture power over priors on $\overline T$,
\[
 F(\pi)=\sup_{0\le\phi\le1,\,E_0\phi\le0.1} E_0[\phi L_\pi],
 \qquad L_\pi=\int\ell_{-tu}\,d\pi(u).
\]
The likelihoods vary continuously in $L^1$ under weak convergence of the priors, so $F$ attains its minimum. For each prior there is a unit vector $v$ with $E_\pi(v^\top\theta)^2>0$. The likelihood then has positive second derivative along $v$. Each line parallel to $v$ meets a level set at most twice, so the level sets have Gaussian measure zero by slicing. The likelihood has connected range and the Gaussian law has full support. Its upper $0.1$ quantile is therefore unique, and the Neyman--Pearson test thresholds at this quantile.

To bound the power in direction $u$, perturb a minimizer $\pi_*$ to $\pi_\epsilon=(1-\epsilon)\pi_*+\epsilon\delta_u$. The quantiles converge by convergence in law and strict increase of the limiting distribution function at its quantile. Since the limiting level set is null, the optimal indicators $\phi_\epsilon$ converge almost surely. Their level feasibility gives $F(\pi_*)\ge E_0[\phi_\epsilon L_{\pi_*}]$, hence
\[
 0\le F(\pi_\epsilon)-F(\pi_*)\le
 \epsilon E_0[\phi_\epsilon(\ell_{-tu}-L_{\pi_*})].
\]
After division by $\epsilon$, the envelope $\ell_{-tu}+L_{\pi_*}$ permits dominated convergence. Thus the test at $\pi_*$ has power at least $F(\pi_*)$ in every direction. No level-$0.1$ test can have greater minimum power, since its average under $\pi_*$ is at most $F(\pi_*)$. Gaussian total variation makes optimal worst-case power $1/2$-Lipschitz in $t$. It starts at $0.1$ and reaches $0.9$ by Corollary~3, so the feasible set has a positive minimum.

\textbf{A planar fixed-prior example.} Write $B_\pi=a_\pi^2 E_{\pi\otimes\pi}\exp(\theta^\top\theta'/4)$. We can make $B_\pi$ arbitrarily large by increasing the common radius of shifts in the plane. Put mass $1/2$ on one vertex of a regular $(m+1)$-gon of circumradius $m$ centered at zero, and $1/(2m)$ on each other vertex, $m\ge2$. The disks of radius $1/2$ centered at $u/2$ for the vertices $u$ are disjoint since the minimum center distance is $m\sin(\pi/(m+1))\ge 2m/(m+1)>1$. Let $c$ be the standard planar Gaussian mass of such a disk centered at zero. On each of the $m$ disks for the smaller atoms, keep just the corresponding term in $L_\pi$ and use $\sqrt{\ell_u}=e^{-m^2/8}\ell_{u/2}$. Summing gives $a_\pi\ge c\sqrt{m/2}\,e^{-m^2/8}$. The heavy atom paired with itself gives $B_\pi\ge c^2 m/8$.

\textbf{Two opposite shifts.}
For a mixing law $\pi$ let $L_\pi$ be its likelihood under the standard Gaussian null and $\theta,\theta'$ be independent draws from $\pi$.
Even two shifts of equal norm can violate the unit bound. On $\{-t,t\}$ assign probabilities $p=0.9$ and $1-p$. The inequality
$0\le\sqrt x+\sqrt y-\sqrt{x+y}\le(xy)^{1/4}$ and
$\ell_t\ell_{-t}=e^{-t^2}$ give
\[
 E_0\sqrt{L_\pi}=e^{-t^2/8}(\sqrt p+\sqrt{1-p})+O(e^{-t^2/4}).
\]
Thus $(E_0\sqrt{L_\pi})^2 E e^{\theta^\top\theta'/4}$ tends to
$(\sqrt p+\sqrt{1-p})^2(p^2+(1-p)^2)=1.312>1$.

\textbf{A minimizing law may need the closure.}
For the real-order version of Corollary~3 let
$T=\{(\cos t,\sin t):0<t<\pi/2\}$.
The equal mixture of the endpoints of $\overline T$ has moment objective
\[
 f(q)=(2\Gamma(q+1))^{-1/q}.
\]
The value at $3/2$ exceeds $f(1)=f(2)=1/2$ because $\Gamma(5/2)=3\sqrt\pi/4<\sqrt2$. Convexity of $\log\Gamma$ gives $\Gamma(q+1)\ge2^{q-1}$ for $q\ge2$ by extrapolating the secant through $q=1,2$. The maximum is therefore attained at some $q_*\in(1,2)$. For any nondegenerate law on the open arc, $C=\theta^\top\theta'$ lies in $(0,1]$ with positive probability of $C<1$. Thus $E C^{q_*}>E C^2\ge1/2$ by the trace bound. A point mass also has $E C^{q_*}>1/2$. Every law on $T$ has strictly larger objective than the endpoint mixture, but symmetric pairs approaching the endpoints converge to its value by the uniform tail bound of Section~3.1. For integer orders the same argument uses $EC>EC^2$ for a nondegenerate law. Passing to $\overline T$ admits the minimizing endpoint mixture used here.

\textbf{A posterior identity.}
Under standard Brownian reference law $P$, fix a single prior on $\overline T$, a closed subset of the unit sphere, and set
\[
 Z_t=\int e^{-u^\top W_t-t/2}\,d\pi(u),\qquad
 m_t=\frac{\int u e^{-u^\top W_t-t/2}\,d\pi(u)}{Z_t},
 \qquad\frac{dQ_t}{dP}=\frac{\sqrt{Z_t}}{E\sqrt{Z_t}} .
\]
The measures $Q_t$ are separate tilts at the indicated times. From $dZ_t=-Z_t m_t^\top dW_t$ and It\^o's formula,
\[
 d\sqrt{Z_t}=-\tfrac12\sqrt{Z_t}\,m_t^\top dW_t
              -\tfrac18\sqrt{Z_t}\|m_t\|^2\,dt,\qquad
 -8\log E\sqrt{Z_s}=\int_0^s E_{Q_t}\|m_t\|^2\,dt .
\]
The martingale term has zero mean since $\|m_t\|\le1$ and $EZ_t=1$. Given the path up to $t$, two independent draws from the posterior have expected inner product $\|m_t\|^2$. Minimizing the integral over one prior for the entire path yields $-8\log\mathsf{Aff}(-\sqrt s\,\overline T)$. By (10), this value lies between $4\log\mathcal E(-\sqrt s\,\overline T/2)$ and $4\log\mathcal E(-\sqrt s\,\overline T)$.

\section{Overlap rates and equal shapes}\label{supp:2}
\textbf{An alternative proof for equal shapes.}
Here $H$ is the overlap of two independent uniform blocks, $\mu$ is the aggregate per-entry mean or root mean square and $m$ is the block count. Take $b_+(x)=e^x$ and $b_\pm(x)=\cosh x$. The amplitude constraints are set to equality with zero outside the chosen blocks.

To prove (9) even when the signal concentrates on a few entries, consider compact boundary alternatives of equal shapes and aggregate mass or energy as in Corollary 1. Since (13) is one plus a squared Hilbert norm, averaging a minimizing prior over symmetries preserves optimality. We use uniform axis or vertex permutations, and also under all entry sign flips for signed signals. Before permuting, assign each alternative the first compatible ordered decomposition in a fixed list of the finitely many placements.

Let $\theta,\theta'$ be independent draws from the symmetrized prior. In the positive case exponential factors for block pairs are at least one. In the signed case averaging independent signs first gives a product of hyperbolic cosines, each at least one. Thus the excess energy dominates the sum of single-pair excesses. Choose one block index uniformly in each draw independently. Conditional on the two selected support sets, their contents are drawn independently from the same randomly relabeled template law, restricted to the common coordinates. More explicitly, the selected shape is constant. Each support is uniform independently of its index and its original contents. Conditional on the supports, the two embeddings of the intersection into their original blocks are independent uniform injections on the shared axis labels or vertices. Consequently the two restricted vectors $x,x'$ in the same ordering of the $h>0$ common entries are identically distributed and independent. In the signed case $E\|x\|^2\ge h\mu^2$, by the aggregate assumption. In the positive case each coordinate has expectation at least $\mu$.

The positive pair kernel has expectation at least $e^{h\mu^2}$ by Jensen. For the signed case, averaging the common law of $x,x'$ over rotations in $\mathbb R^h$ can only decrease its exponential energy, by (13). After rotation averaging, the kernel series has only even powers. Its order $2j$ term is proportional to $(E\|x\|^{2j})^2 E S_1^{2j}$, where $E\|x\|^{2j}\ge (h\mu^2)^j$. Thus

\begin{equation}\label{seq:1}
E e^{x^\top x'}\ge E e^{h\mu^2 S_1}
= E\prod_{i=1}^h\cosh(\sqrt h\,\mu^2|S_i|)
\ge \cosh(\sqrt{2/\pi}\,\mu^2)^h ,
\end{equation}

where $S$ is uniform on the unit sphere in $\mathbb R^h$. The equality uses rotation and independent signs. The final inequality follows by Jensen for the exponential and $\log\cosh$, and $\sqrt h\,E|S_1|\ge\sqrt{2/\pi}$ by the independent radius of a standard Gaussian. When $h=0$ the factor is one. This proves a lower bound on the minimum energy by $1+m^2 E[b_\sigma(c\mu^2)^H-1]$ for an absolute $c>0$. For instance, if $\mu$ makes $m^2 E[b_\sigma(c\mu^2)^H-1]\ge1$, (10) at twice this amplitude and Jensen at further dilation yield an oracle test at any prescribed fixed error. The monotone extension of Section~5.4 applies by scaling the whole selected support to the required total. The proof uses the aggregate condition and equal shapes. It does not substitute for the simultaneous argument in Section 5.

\textbf{Optimality of (25).}
In each geometry take side length or vertex count $k$ and ambient size $k^2$, with $k\to\infty$ first. Each label overlap $X$ converges to a Poisson variable $P$ of mean one, with convergence of all fixed moments. Indeed $E(X)_j=(k)_j^2/(k^2)_j\to1$ for every fixed $j$ and the ratio is at most one. Expanding $E(1+z)^X$ gives convergence to $e^z$ by dominated convergence for any fixed real $z$. Thus positive overlap probabilities also converge to positive limits.

The limiting constant comes from the Bell moments of $P$ (see also Ahle~\cite{Ahl}). As $p\to\infty$,
\[
 \|P\|_p\sim p/(e\log p).
\]
Use $z=\log p-\log\log p$ and $x^p\le(p/(ez))^p e^{zx}$ for the upper bound. The remaining factor $(E e^{zP})^{1/p}$ tends to one. For the lower bound take the atom at $\lfloor p/\log p\rfloor$ and apply Stirling. For a product of $r$ independent copies the norm is the $r$th power of this expression. For $\binom Pr$ the norm is asymptotic to $\|P\|_{rp}^r/r!$, by the upper bound $P^r/r!$ and the same single-atom lower bound now at $\lfloor rp/\log(rp)\rfloor$. Thus in both limiting laws $H_\infty$,
\[
 \lim_{\ell\to\infty}\Pr(H_\infty>0)^{1/\ell}
   \left(\frac{\|H_\infty\|_{2\ell}}{\|H_\infty\|_\ell}\right)^2=4^r.
\]
A uniform bound in (25) passes to the limit for each fixed $\ell$, proving necessity of this base.

\textbf{Proof of Proposition 1.}
Start with (32) and optimize over the same integer order on all axes.

For $X\sim\mathrm{Hyp}(n,k,k)$ and $\lambda=k^2/n$, the expansion into falling factorials gives

\begin{equation*}
E X^\ell=\sum_{h=1}^{\min(\ell,k)}
S(\ell,h)\,\frac{(k)_h^2}{(n)_h}.
\end{equation*}

Here $S(\ell,h)$ is a Stirling number of the second kind. The number $h!S(\ell,h)$ of onto maps is at most $h^\ell$ and at least $h!\,h^{\ell-h}$ by requiring the first $h$ labels to be distinct. Also $(k/e)^h\le(k)_h\le k^h$. Set $M_\ell=\max_{1\le h\le\min(\ell,k)} h^\ell(\lambda/h)^h$. It follows that

\begin{equation*}
e^{-2\ell} M_\ell\le E X^\ell\le \ell e^{2\ell}M_\ell .
\end{equation*}

Multiply over axes and take $\ell$-th roots in (32), using $\ell/e\le(\ell!)^{1/\ell}\le\ell$. The infimum is over $h$ and a \emph{common} integer $\ell\ge\max_a h_a$ of $\ell\exp(L_h/\ell)/\prod_a h_a$. For fixed $h$,
\[
 \frac{d}{du}\left(u e^{L_h/u}\right)=e^{L_h/u}(1-L_h/u).
\]
The constrained minimum is at $q_h$, including the lower endpoint when $L_h\le0$. Rounding an interior minimizer up costs at most a factor of two, since the exponential factor decreases and the linear factor at most doubles.

\textbf{Proof of Proposition 2.}
We have $E H\asymp_r\lambda^r$. For hypergraphs use $E\binom Xr=(k)_r^2/(r!(n)_r)$. Since $e^{sH}-1\ge H(e^s-1)$ for integer $H\ge0$, (8) gives the first upper bound. Complete coincidence has probability $\binom nk^{-r}$ for an array and $\binom nk^{-1}$ for a hypergraph, and then $H\gtrsim_r k^r$. Inserting this event gives the second upper bound by $\binom nk\le(en/k)^k$.

Define the size-biased overlap $H^\sharp$ by $E f(H^\sharp)=E[H f(H)]/E H$. The elementary inequality

\begin{equation*}
m^2 E(e^{sH}-1)\le m^2 s E H\,E e^{sH^\sharp}
\end{equation*}

keeps the factor $EH$ explicit even when intersections are rare. In an array the factors of $H^\sharp$ are independent $1+\mathrm{Hyp}(n-1,k-1,k-1)$. In the hypergraph case $H^\sharp$ has the law of $\binom{r+\mathrm{Hyp}(n-r,k-r,k-r)}r$. To see this, condition the second block on containing a specified entry of the first, then use exchangeability. A zero residual sample size means a deterministic zero count, including at $n=k=r$.

Let $T$ be the maximum of the residual hypergeometric counts, just one in the hypergraph case. Its tail for integers $t\ge1$ satisfies

\begin{equation*}
P(T\ge t)\le r(e\lambda/t)^t,\qquad H^\sharp\le C_r(1+T^r).
\end{equation*}

Indeed the residual means are at most $\lambda$ and the expected binomial coefficient of order $t$ is at most $(e\lambda/t)^t$ by sampling without replacement. For $t>e^2\lambda$ and $t\le k$, the function $\log(t/(e\lambda))/t^{r-1}$ is nonincreasing. Its value at $k$ is at least $\log(e n/k)/(3k^{r-1})$ whenever this range is nonempty. Hence if $s\le c_r\log(e n/k)/k^{r-1}$ with $c_r$ small enough,

\begin{equation*}
C_r s t^r\le\tfrac12 t\log(t/(e\lambda)).
\end{equation*}

Summing the tail above $e^2\lambda$ gives a bound for $E[e^{C_r s T^r}\ind_{\{T>e^2\lambda\}}]$ by a constant times $\sum_{t\ge1}e^{-t/2}$. On the complementary event $T^r\le e^{2r}\lambda^r$. Thus $E e^{s H^\sharp}\le C'_r e^{C'_r s}$ whenever also $s\lambda^r\le1$.

Write $z=m^2\lambda^r$ and take $s$ to be a sufficiently small multiple $c$ of the minimum in (33). Then $s\lambda^r\le c/m^2$ and (35) is at most

\begin{equation*}
C''_r c\,z\log(1+1/z)(1+1/z)^{C'_r c}.
\end{equation*}

For $C'_r c\le1/2$ the expression without $C''_r c$ is bounded uniformly over $z>0$, by its limits at zero and infinity and continuity. Reducing $c$ makes (35) at most one. This completes the proof.

\textbf{The distinct-width example in Section 6.4.}
Use $n=b^2$, $m=\lfloor b/\log n\rfloor$, $k'_i=\lfloor bi/m\rfloor$, $a_i=i/m$, $\Lambda_n=\log(n/m^2)$ and the roots $s_I$ of the main text.
For $s=t^2$ put $w=e^s-1$, $w_{ij}=e^{sa_i a_j}-1$ and $X_{ij}\sim\mathrm{Hyp}(n,k'_i,k'_j)$. The row overlap is Bernoulli with mean $1/n$. The factorial expansion from Section~6.3 gives
\[
 \begin{aligned}
 E e^{sa_i a_j X_{ij}}
 &=\sum_{h=0}^{\min(k'_i,k'_j)}
   \frac{w_{ij}^h}{h!}\frac{(k'_i)_h(k'_j)_h}{(n)_h}\le e^w,\\
 D_+(\sqrt s;\mathcal P_I)
 &=\frac1n\sum_{i,j\in I}\big(Ee^{sa_i a_j X_{ij}}-1\big)
 \le \frac{|I|^2}{n} e^w .
 \end{aligned}
\]
Hence $e^{s_I}-1\ge\log(n/|I|^2)$, at least $\Lambda_n$ on the full list and at least $\eta\log n$ for the indicated sublists. Conversely the singleton $I=\{m\}$ already works at $w=2\log n$. Indeed for $i=j=m$ the factorial ratio is $1+o(1)$ uniformly through $\lfloor4\log n\rfloor$, since $(\log n)^2/b\to0$. The truncated series is then at least $(1-o(1))n^2$ by the Poisson tail bound, as required.

To see how distinct widths contribute to the full list, write $\Lambda=\Lambda_n$ and take $w=\Lambda+\sqrt\Lambda$. Restrict to $i,j$ with $i/m,j/m\ge1-\Lambda^{-2}$. There are at least $m^2/\Lambda^4$ such ordered pairs. Uniformly on these pairs,
\[
 0\le w-w_{ij}\le 2(1+w)s/\Lambda^2=o(1).
\]
For $h\le 4\Lambda$ the logarithm of the factorial ratio is
$O(h/\Lambda^2+h^2/b)=o(1)$ uniformly, by expanding the logarithms of its factors. The same truncation argument thus gives $E e^{sa_i a_j X_{ij}}\ge(1-o(1))e^w$. The contribution of these pairs alone is at least $(1-o(1))e^{\sqrt\Lambda}/\Lambda^4\to\infty$. This brackets the full root and proves both claims.

\section{Test construction and low degrees}\label{supp:3}
\textbf{A finite likelihood problem.}
On the calibrated boundary $2cA_{\sigma,1}$ of Section~5.4 take a Euclidean $\epsilon/4$-net with centers in the boundary. In the signed case close the net under the sign group. Maximize affinity over priors on the net. In the signed model \emph{average the maximizing prior} over coordinate sign flips. Invariance and concavity preserve optimality, and this averaging gives the symmetry used in the monotonicity argument. Reject when the likelihood exceeds one.

The energy of the half-scaled net is at least that of the half-scaled boundary, since the minimization is over fewer priors. Each error at the centers is at most $\epsilon/4$. Two Gaussian translates of identity covariance have TV distance at most half the Euclidean distance of the means. Thus the extra miss probability on the boundary is at most $\epsilon/8$. Monotonicity extends the bound to (3). The union of the two tests has summed risk at most $7\epsilon/8$. For a trial mixture $L$, upper bounds on $E_0\sqrt L$ and on $E_0(\ell_u/\sqrt L)$ at all centers suffice to certify its errors as in (11). The optimization has one weight per net point, so its dimension can grow rapidly with the size of the boundary.

\textbf{A randomized polynomial construction.}

The moment bound (28) guarantees a large polynomial value at the true mean for at least one order. To use that signal in noisy data we add an imaginary Gaussian vector. A random rotation then controls how often noise reduces the modulus of the polynomial. Write $N=|\Omega|$, $p_+=1$, $p_\pm=2$, and use the type sums $U_{\sigma,\ell}$ of Section~5.3.

For a real symmetric tensor $U$ of degree $q\ge1$, write $P_U(z)=\langle U,z^{\otimes q}\rangle/\sqrt{q!}$, using the complex-linear polynomial extension. Add an independent $G'\sim N(0,I)$ to the observation in the imaginary direction. If $Z=G+iG'$, then

\begin{equation}\label{seq:2}
E|P_U(Z)|^2=2^q\|U\|^2,\qquad
P\big\{|P_U(\theta+Z)|\ge 2^{-q/\delta}|P_U(\theta)|\big\}
\ge1-\delta,\quad 0<\delta<1 .
\end{equation}

For the first identity use the symmetric word basis from Section 5.1. Different complex monomials are orthogonal by independent phase invariance of the coordinates. Their squared norms are $E|Z^\alpha|^2=2^q\alpha!$ for $|\alpha|=q$, because each squared radius has an exponential distribution of mean two.

For the second claim suppose $P_U(\theta)\ne0$. For fixed complex $z$, factor the univariate polynomial
\begin{equation*}
P_U(\theta+wz)/P_U(\theta)=\prod_{j=1}^{q'}(1-c_j w),\qquad q'\le q .
\end{equation*}
The constant term is one. For $\varphi$ uniform on $[0,2\pi)$ and $0<u<1$, the disk of radius $u$ about $1$ subtends an angle $2\arcsin u$ at the origin. Thus
\[
 \Pr\{|1-ce^{i\varphi}|<u\}\le \arcsin(u)/\pi\le u/2.
\]
This also holds for $c=0$. With $\log^-x=\max\{0,-\log x\}$, integrating at $u=e^{-t}$ gives $E\log^-|1-ce^{i\varphi}|\le\int_0^\infty e^{-t}/2\,dt=1/2$. Subadditivity bounds the expected negative log part of the product by $q/2$. Markov's inequality at $(q/\delta)\log 2$ gives failure probability at most $\delta/(2\log 2)<\delta$. Average over $z=Z$ and use $e^{i\varphi}Z\stackrel{d}=Z$ for an independent phase. If $P_U(\theta)=0$ the lower bound is automatic. We factor only for fixed $z$ and integrate the resulting bound on the polynomial itself.

\textbf{One vote at fixed error.} Set $\eta=1/4$ and $N=|\Omega|$. For both choices of $\sigma$ and $\ell=1,\ldots,24N$, compute $P_{U_{\sigma,\ell}}(Y+iG')$ at degree $q=p_\sigma\ell$. Reject if at least one modulus is at least

\begin{equation}\label{seq:3}
2^{q/2}\sqrt{8\cdot 2^\ell/\eta}\ \|U_{\sigma,\ell}\|.
\end{equation}

The first part of (\ref{seq:2}) bounds each null crossing probability by $\eta/(8\cdot2^\ell)$. Summing over orders and both sign models gives null error at most $\eta/4$. We next show why the first $24N$ orders capture enough signal for power. Take any normalized profile $b$ satisfying (18) with total one. With $v_i$ the block volume, a diagonal full coincidence has probability at least $2^{-N}$, since there are at most $2^N$ distinct supports. Thus $2^{-N}(b_\sigma(b_i^2)^{v_i}-1)\le1$. Since $b_\sigma(x)\ge e^x/2$ in both models and $v_i\le N$, we obtain $b_i^2 v_i\le(2N+1)\log2\le3N$. By Cauchy--Schwarz all pairwise inner products between flat signals on individual blocks are bounded in modulus by $3N$. The $\ell$-th term in (18) is at most $N^2(3N)^q/q!$. At $\ell>24N$ this is at most $N^2 2^{-\ell}$, so the tail is smaller than $1/4$. Some $\ell\le24N$ contributes at least $2^{-\ell-1}$.

By (28), the noiseless polynomial value at amplitudes $C b_i$ is at least $K_r^{-\ell} C^q 2^{-(\ell+1)/2}$. For a sufficiently large $C=C'_r$, this exceeds (\ref{seq:3}) times $2^{4q/\eta}$ for every $\ell$, since $\|U_{\sigma,\ell}\|\le\sqrt{\ell^r+r\ell}$. Equation (\ref{seq:2}) with $\delta=\eta/4$ bounds the miss probability by $\eta/4$ uniformly. Since (28) applies to the actual entries, this bound covers nonflat blocks and all permitted outside means.

\textbf{Amplification from one observation.}
Use equal Gaussian thinning as in Neufeld et al.~\cite[Algorithm~2 and Table~3]{Thin}, rescaled to unit variance. Take $J_{\rm vote}$ to be the smallest odd integer at least $8\log(4/\epsilon)$ and abbreviate it by $J$ here. Generate independent $N(0,I_N)$ vectors $G_1,\ldots,G_J$ independently of $Y$. Put
\[
 Y^{(j)}=Y/\sqrt J+G_j-\overline G,\qquad
 \overline G=J^{-1}\sum_{j=1}^J G_j .
\]
At each fixed mean $\theta$, the joint law is Gaussian with means $\theta/\sqrt J$ and block covariances $(J^{-1}+\ind_{\{j=k\}}-J^{-1})I_N$. Conditioning on $Y$ would leave the inputs dependent. At each fixed mean, averaging over $Y$ cancels the off-diagonal covariances and makes the inputs independent. Use fresh imaginary noise for each vote. At amplitudes at least $C'_r\sqrt J\, b_i$, each vote errs with probability at most $1/16$ under either hypothesis. Hoeffding's inequality bounds each majority error by $e^{-J/8}\le\epsilon/4$. For a deterministic rule let $p(Y)$ be the conditional probability of a majority rejection over all auxiliary draws. Since $\ind_{\{p\ge1/2\}}\le2p$ and $\ind_{\{p<1/2\}}\le2(1-p)$, thresholding at $1/2$ at most doubles each unconditional error. This deterministic rule attains (6) with a possibly larger constant. Evaluating it requires integration over the auxiliary draws.

\textbf{Evaluation.}

For each label set $A$ on the axes, let $B(A)$ be the induced block of entries. For hypergraphs take the induced edge set on the vertex set $A$. The unnormalized sum using only labels in $A$ is $F(A)=(\sum_{c\in B(A)}z_c^{p_\sigma})^\ell/\ell!$. For an array take $A=(A_1,\ldots,A_r)$. The sum using every label is
\[
 \sum_{A'_1\subseteq A_1,\ldots,A'_r\subseteq A_r}
 (-1)^{\sum_a(|A_a|-|A'_a|)}F(A'_1,\ldots,A'_r).
\]
Here $B(A')=\prod_a A'_a$. For a hypergraph sum over vertex subsets $A'\subseteq A$ with sign $(-1)^{|A|-|A'|}$. A word missing even one label cancels. Sum over label sets with the same type and divide by the norm of that type's unnormalized vector in Section 5.3. For the squared normalizers the corresponding cumulative sums are $|B(A)|^\ell/\ell!$ and $4^\ell(|B(A)|/2)^{\overline\ell}/\ell!$, respectively, from (23) with deterministic support. Empty types are skipped.

\textbf{Truncation at fixed order.} Truncating the vote at $d$ costs $O_{r,d}(N^d)$ operations per vote. There are at most $d$ labels per axis or $rd$ vertices, hence $O_{r,d}(N^d)$ label sets since $n^r=O_r(\binom nr)$. Each costs $O_{r,d}(1)$ operations including subsetting and normalization. With the notation of Section~8, if $D_{\sigma,\le d}(t_\sigma)\ge\kappa>0$, some term with $\ell\le d$ contributes at least $\kappa 2^{-\ell}$. Replacing $2^{-(\ell+1)/2}$ in the power argument by $\sqrt\kappa\,2^{-\ell/2}$ justifies truncation. These costs count real arithmetic and Gaussian sampling, excluding exact conditional derandomization.

\textbf{General shifts.} For compact $A$ with $\mathcal E(A)\ge2$, the closed convex hull of $\{\Phi(\theta):\theta\in A\}$ has distance at least one from zero by (13). Its nearest vector, normalized to length one, is a symmetric tensor sequence $U$ satisfying $\sum_{q\ge1} P_{U_q}(\theta)\ge1$ on $A$. For each $\theta$ some $P_{U_q}(\theta)\ge2^{-q}$. Use (\ref{seq:2}) on every nonzero component with null budgets $2^{-q}/16$, hence thresholds $4\cdot2^q\|U_q\|$. At a sufficiently large absolute dilation the witnessing component passes with probability at least $15/16$ by (\ref{seq:2}) with $\delta=1/16$. Applying the same majority vote to this countable family gives the detection rate for compact $A$.

\textbf{Proof of Proposition 3.}
Use the expansion (18) evaluated at $t=t_\sigma$, normalized to have sum one. In this paragraph $N=|\Omega|$.

Write $p=p_\sigma$ and $q=p\ell$. For each ordered pair define $Z=t_\sigma^2 a_i a_j H_{ij}$ in the positive model. In the signed model replace $H_{ij}$ by a sum of $H_{ij}$ independent fair signs given the overlap. Let $\nu$ be the sum of these pair laws of $Z$. Then $D_{\sigma,\ell}(t_\sigma)=\int |z|^q\,d\nu(z)/q!$ by (5). Cauchy--Schwarz gives
\[
 D_{\sigma,\ell}(t_\sigma)^2
 \le\frac{p!(2q-p)!}{(q!)^2}\Delta_\sigma D_{\sigma,2\ell-1}(t_\sigma)
 \le 4^q\Delta_\sigma ,
\]
since the factorial ratio is $\binom{2q}q/\binom{2q}p$ and every term at the root is at most one. Multiply the square root by $\beta^{2q}$ and sum the geometric bound.

In particular $\Delta_\sigma\ge\delta:=(\kappa/2^{1+p_\sigma d})^2$. Put $x=\log(4/\epsilon)$. Reject if
\[
 N^{-1/2}\sum_c Y_c\ge\sqrt{2x}
 \quad\text{or}\quad
 \|Y\|^2-N\ge 2\sqrt{Nx}+2x .
\]
Each null tail is at most $e^{-x}$. For the second, the centered log moment generating function at $0<s<1/2$ is at most $Ns^2/(1-2s)$, so take $s=\sqrt x/(\sqrt N+2\sqrt x)$. At $C t_+$ the first statistic has mean at least $C\sqrt\delta$. At $C t_\pm$ put $\lambda=\|\theta\|^2\ge C^2\sqrt{2N\delta}$. For $s>0$ Gaussian integration gives
\[
 \log E_\theta e^{-s(\|Y\|^2-N-\lambda)}
 =N(s-\tfrac12\log(1+2s))+\frac{2s^2\lambda}{1+2s}
 \le (N+2\lambda)s^2.
\]
Thus with probability at least $1-e^{-x}$ the second statistic is at least $\lambda-2\sqrt{(N+2\lambda)x}$. The miss bound follows as soon as $C\sqrt\delta\ge2\sqrt{2x}$ in the positive case or $\lambda\ge16(\sqrt{Nx}+x)$ in the signed case. Both hold for a sufficiently large common multiple of $\sqrt x$ depending only on $d,\kappa$.

\textbf{Likelihood projections for specified priors.}
To relate Proposition~3 to the low-degree likelihood ratio, we must specify how the blocks are placed. We use the full packing prior of Lemma 2, the priors constructed under (A) or (B), or the single uniform block, with flat signals and the specified sign law. More generally it suffices that (17) hold coefficientwise for the scaled mixture. Let $L_t$ be its likelihood, $\gamma_\sigma$ its comparison factor, and $\Pi_{1:s}$ the orthogonal projection in $L^2(P_0)$ onto Hermite degrees one through $s$, excluding the constant. Then
\[
 D_{\sigma,\le d}(t)
 \le \|\Pi_{1:p_\sigma d}L_t\|_2^2
 \le \exp\!\big(D_{\sigma,\le d}(\gamma_\sigma t)\big)-1 .
\]
Indeed, for independent shifts $X,X'$ from the prior at $t=1$, the coefficient of $t^{2q}$ in $E_0 L_t^2$ equals $E(X^\top X')^q/q!$. By the Gaussian Hermite generating function this is precisely the squared norm of degree $q$ in $L_1$ (see Kunisky, Wein and Bandeira~\cite[Theorem~2.6, arXiv version]{KWB}). Retain degrees through $2p_\sigma d$ in (17), subtract the constant, and use nonnegativity to bound the truncated exponential by the full exponential of the truncated sum. In the signed model the odd Hermite degrees vanish.

Under this coefficientwise hypothesis, if $\Delta_\sigma\to0$ and $\gamma_\sigma$ stays bounded, then at any fixed multiple of $t_\sigma$ the projection norm tends to zero even for $d=o(\log(1/\Delta_\sigma))$, by Proposition 3 with $\beta=\max(1,\gamma_\sigma t/t_\sigma)$. By Cauchy--Schwarz the difference in expectations between this mixture and the null then vanishes uniformly over polynomials of degree at most $p_\sigma d$ and unit null variance. Hence strong separation in the sense of Choi, Patil and Rinaldo~\cite[Definition~2]{CPR} fails at these degrees. To see what a fast test can exploit beyond these moments, consider a single positive cell among $N$ entries. Here $t_+^2=\log(1+N)$ and $\Delta_+=\log(1+N)/N$. Scanning for the largest entry costs $O(N)$ and attains the rate. At threshold $\sqrt{2\log(2N/\epsilon)}$ its null error is at most $\epsilon/2$ by a union bound, and a shift exceeding the threshold by $\sqrt{2\log(2/\epsilon)}$ suffices for the same miss bound.

\textbf{Degree scale for a singleton.}
At the root for this singleton, $D_{+,\ell}=(\log(1+N))^\ell/(N\ell!)$. Thus the coefficients form the distribution of a Poisson variable of mean $\log(1+N)$ conditional on being positive. Its mass lies at orders asymptotic to $\log N$, also the order of $\log(1/\Delta_+)$. Thus sufficiently large constant multiples of this logarithm already capture a positive fraction of the mass.

\textbf{Why marginal placement laws do not suffice.}
The placement law matters even for cells with uniform marginals. Take $m$ positive unit blocks, all weights one, in an $m^2$ by $m$ array. Choose one row uniformly and occupy it completely, assigning columns to the blocks by a uniform permutation. Each block is marginally uniform and the profile satisfies (2), but this prior reuses a row. By (5), $t_+^2=\log(1+m)$ and $\Delta_+=\log(1+m)/m\to0$. Put
\[
 T=\sum_{i=1}^{m^2}\left[\left(m^{-1/2}\sum_{j=1}^m Y_{ij}\right)^2-1\right],
 \qquad \lambda=m\log(1+m).
\]
Under the null $T$ has mean zero and variance $2m^2$. At amplitude $t_+$, conditionally on any planted row, $T+m^2$ has a noncentral chi-square law with $m^2$ degrees of freedom and noncentrality $\lambda$. Its conditional law is independent of the row. Thus the mixture gives $T$ mean $\lambda$ and variance $2m^2+4\lambda$. Since $\lambda/\sqrt{2m^2+4\lambda}\to\infty$, this quadratic statistic strongly separates the two laws. Indeed, independent shifts have inner product $\lambda$ with probability $1/m^2$ and zero otherwise. The squared norm of the degree-two projection is exactly $\lambda^2/(2m^2)$, which diverges. This prior cannot satisfy (17) coefficientwise with bounded $\gamma_+$.

\section{The exact Gaussian deficit}\label{supp:4}

For a nonempty compact $A\subset\mathbb R^d$ and $c>0$, write
\[
 F(q)=\min_\pi D_q(Q_{\pi,\sqrt{c/q}}\|\gamma),\quad
 Q_{\pi,t}=\int N(tu,I)\,d\pi(u),\quad \gamma=N(0,I).
\]
Here we minimize over priors on $A$ and recover (41) by taking $c=1/2$. For $q>0$, $q\ne1$, write $D_q(Q\|\gamma)=(q-1)^{-1}\log E_\gamma[(dQ/d\gamma)^q]$ and use relative entropy at $q=1$. Fix $q\ne1$ and set $s=c/q$. To apply the Gaussian inequality to each component, we first show that the same normalizing constant works for almost every component of a minimizing prior $\pi$. Write
\[
 P_u=N(\sqrt s\,u,I),\quad Q=Q_{\pi,\sqrt s}=L\gamma,\quad
 Z=E_\gamma L^q,\quad R=L^q\gamma/Z .
\]
The directional derivative toward $\delta_u$ is
\[
 \frac{q}{q-1}\left(\frac{E_{P_u}L^{q-1}}Z-1\right)\ge0 .
\]
This derivative is nonnegative and integrates to zero under $\pi$, so it vanishes $\pi$-almost surely. Consequently $R_u=L^{q-1}P_u/Z$ is a probability for $\pi$-almost every $u$ and $R=\int R_u\,d\pi$. In particular $dR_u/dP_u=dR/dQ$ as functions of the observation.

For a smooth positive density $f$ relative to $P$ denote the relative Fisher information by $I(fP\|P)=\int\|\nabla\log f\|^2 f\,dP$. We claim that
\begin{equation}\label{seq:4}
 -F'(q)=\frac{1}{(q-1)^2}
 \int\left[\tfrac12 I(R_u\|P_u)-D_1(R_u\|P_u)\right]d\pi(u).
\end{equation}
For fixed $\pi$ put $B(q,s)=D_q(Q_{\pi,\sqrt s}\|\gamma)$. Direct differentiation and Gaussian integration by parts give
\[
 \partial_q B=\frac{D_1(R\|Q)}{(q-1)^2},
 \qquad \partial_s B=\frac{q}{2s}E_R\|\nabla\log L\|^2 .
\]
Indeed $2s\partial_s L=-(\Delta-x^\top\nabla)L$ follows by differentiating each Gaussian likelihood and integrating over the prior. Along $s=c/q$ the chain rule adds $-(s/q)\partial_s B$ to $\partial_q B$. The entropy and Fisher information of $R$ relative to $Q$ equal the corresponding component averages because the density ratios coincide. Since $\nabla\log(dR/dQ)=(q-1)\nabla\log L$, this yields (\ref{seq:4}) for the derivative holding the optimizing prior fixed.

To differentiate the optimum, first restrict $q,s$ to compact positive intervals. All likelihoods then lie between $\exp(\pm C(1+\|x\|))$ for some $C$ depending on $A$ and the ranges. The same upper envelope enlarged by polynomial factors bounds the differentiated integrands. Dominated convergence gives continuity in the weak topology on priors of $B$ and its partial derivatives away from $q=1$. To extend this argument through $q=1$, observe that $\log E_\gamma L^q$ vanishes there for all $s$ and priors, so its quotient by $q-1$ is the integral of its order derivative along $1+t(q-1)$, $0\le t\le1$. The same envelopes apply to the mixed and second derivatives. Weak compactness gives a minimizer. Strict convexity or concavity of the corresponding integral determines its density uniquely, and the Gaussian characteristic function never vanishes, so the density determines the prior. Every limit of optimizers as the order changes minimizes at the limiting order. Thus the optimizers vary continuously. Evaluating both objectives at each of the two optimizing priors bounds the difference quotient of $F$ between the two fixed-prior quotients. Continuity gives the same limit for both, proving (\ref{seq:4}).

\textbf{The limit at one.}
For the optimizer at $q=1$, use $s=c$. Taylor expansion gives $\partial_q B(1,c)=\tfrac12\operatorname{Var}_Q(\log L)$. The derivative of $D_1(Q\|\gamma)$ toward $\delta_u$ is $E_{P_u}\log L-E_Q\log L$, so $E_{P_u}\log L=E_Q\log L$ for $\pi$-almost every $u$. By total variance and the same chain rule,
\[
 -F'(1)=\tfrac12\int\!\left[E_{P_u}\|\nabla\log L\|^2-
               \operatorname{Var}_{P_u}(\log L)\right]d\pi(u).
\]
This is the average Gaussian Poincar\'e deficit. The optimizer argument above gives continuity of the derivative. For $q\ne1$ we apply the Gaussian logarithmic Sobolev inequality as stated by Eldan, Lehec and Shenfeld~\cite[Eq.~(1)]{ELS} after translation to each $P_u$. The common normalization established above makes each bracket in (\ref{seq:4}) nonnegative. Hence $F$ is nonincreasing, and integration gives (41) at $c=1/2$.

\section{Sharp scans and the collision estimates}\label{supp:5}

\subsection{Dimensions and notation}\label{supp:5.1}
For possibly unequal array dimensions $n_j$ set $n=\min_j n_j$, $\ell_n=\log n$, $\lambda_j=(\log n_j)/\ell_n$ and
\[
 d(k)=\sum_j\lambda_j k_j,\qquad
 B=\max_k\frac{d(k)}{d(k)-\max_j\lambda_j k_j}.
\]
For these dimensions we use (37)--(39) with this $B$ and $J_k=\prod_j\binom{n_j}{k_j}$. For hypergraphs use $d(k)=k$, $B=1$, $J_k=\binom nk$. By (37), $MK=o(n)$, so full packing is possible. Put $W=\log(eK)$ and $\ell_M=\log(eM)$. Binomial bounds give
\[
 d(k)(\ell_n-W)\le\log J_k\le d(k)\ell_n .
\]
Consequently $u_k=\bar\Phi_{\rm N}^{-1}(1/J_k)\asymp\sqrt{d(k)\ell_n}$ uniformly, and $u_k^2/2\le\log J_k$ for large $n$. Denote the standard normal density by $\varphi$. We use $\varphi(z)z/(1+z^2)\le\bar\Phi_{\rm N}(z)\le\varphi(z)/z$ for $z>0$, by integration by parts.

\subsection{A scan that is uniform in the parameters}\label{supp:5.2}
Let $d_0$ be the unweighted label count and $h_n=(\ell_n/\ell_M)^{1/4}\to\infty$. For positive blocks use the standardized sum threshold $u_k+\delta_k$ with
\[
 \delta_k=\frac{h_n+(r+2)\log(1+d_0)}{u_k}.
\]
Use the absolute standardized sum at the same level for signed singletons. The null probability for one shape after scanning is at most $2e^{-h_n}(1+d_0)^{-r-2}$ by the Gaussian tail ratio. Since each label count admits at most $(1+d_0)^r$ shapes, summing over all shapes costs $O(e^{-h_n})$. Moreover $\sup_k\delta_k\sqrt{\ell_M}=o(1)$ since $\log(1+d_0)/\sqrt{d(k)}$ is bounded.

For signed shapes of volume $v>1$ add $C v\log(e+u_k^2/v)/u_k$ to this increment for a large absolute $C$. The increment still satisfies the required bound by (38). Write $u=u_k$, $T=u+\delta_k$ for this augmented threshold. Uniformly $v=o(u)$ by (38). The chi-square Chernoff bound gives
\[
 \log\big[J_k P_0(\|Y_D\|>T)\big]
 \le \log J_k-u^2/2-u\delta_k+\tfrac v2\log(eT^2/v).
\]
By Mills' bounds the first two terms sum to $O(\log u)$. This and the last term are absorbed by the extra increment since $T/u\to1$ and $v=o(u)$. Reject for any crossing.

The scan changes every threshold slightly. The following bounds control the resulting change in the product even as the number of factors grows. For $m\le M$ and real $y_i$,
\begin{align*}
 \sum_i\varphi(y_i)&\le C_1\sqrt{\ell_M}\,\left(1+\sum_i\bar\Phi_{\rm N}(y_i)\right),\\
 \left|\prod_i\Phi_{\rm N}(y_i+\delta_i)-\prod_i\Phi_{\rm N}(y_i)\right|
 &\le C_2\sqrt{\ell_M}\,\max_i|\delta_i|.
\end{align*}
For the first inequality, terms above $\sqrt{2\ell_M}$ sum to a constant at most, and all others satisfy $\varphi(y_i)\le C\sqrt{\ell_M}\,\bar\Phi_{\rm N}(y_i)$. For the second bound put $z=\sum_i\bar\Phi_{\rm N}(y_i)$. The sum of partial derivatives of the product is at most $e^{1-z}\sum_i\varphi(y_i)$, uniformly $O(\sqrt{\ell_M})$. Integrating along the segment from $y$ to $y+\delta$ gives the second bound. In particular, if $\prod_i\Phi_{\rm N}(y_i)\ge\delta>0$ then $\sum_i\varphi(y_i)=O_\delta(\sqrt{\ell_M})$, since $z\le-\log\delta$.

\subsection{Truncation conditional on the block score}\label{supp:5.3}
Absorb the multiplier $t$ into the normalized amplitudes $\alpha_i=t \tau_i$. For a placement $D$ of shape $k=k_i$, put $d=d(k)$, $u=u_k$, and denote by $Z_D$ its standardized sum. The flat likelihood is $L_{iD}=\exp(\alpha_i Z_D-\alpha_i^2/2)$. Two placements can share an unusually large score on their intersection even if $Z_D\le u$. We therefore impose this cutoff together with a bound on the part of each subblock score left after conditioning on $Z_D$. For each proper, nonempty induced subblock $E\subsetneq D$, let $h=d(k_E)$, $g=\min(h,d-h)\ge1$ and $\rho=|E|/|D|$. Set
\[
 T_0=(r+3)W+4\ell_M+\sqrt{\ell_n}/B,\quad
 b_h=\sqrt{2(gW+T_0)},\qquad
 Z_E-\sqrt\rho Z_D\le \sqrt{1-\rho}\,b_h .
\]
Let $f_{iD}$ equal $L_{iD}$ when all cutoffs hold and zero otherwise. Under the planted law the mean of $Z_E$ is $\sqrt\rho\,\alpha_i$ and its covariance with $Z_D$ is $\sqrt\rho$. The residual on the left is therefore centered Gaussian with variance $1-\rho$ and is independent of $Z_D$.

For fixed counts of labels in $E$, there are at most $e^{gW}$ choices inside $D$. Indeed one can specify either the retained or the removed labels, and weights are at least one. There are at most $(K+1)^r$ count vectors. Thus
\[
 0\le p_i-E_0 f_{iD}\le (K+1)^r e^{-T_0}=o(1/M)
\]
by summing the conditional tail bounds under the planted law, with $p_i=\Phi_{\rm N}(u-\alpha_i)$.

\subsection{Distinct intersecting candidates}\label{supp:5.4}
Draw the placements $D,D'$ independently and uniformly for their respective shapes. Order the shapes so that $d=d(k)\ge d(k')$. If $D\ne D'$ and $E=D\cap D'$ is nonempty, then $E$ is proper in $D$, even if $E=D'$. Define $h,g,\rho$ as in \ref{supp:5.3} and put $s=h-\rho d$. For arrays let $h_j$ count the shared labels on axis $j$, $p_j=h_j/k_j$ and $w_j=\lambda_j k_j/d$. Then
\[
 \rho=\prod_j p_j\le
 \left(\prod_j p_j^{w_j}\right)^{1/\max_j w_j}
 \le (h/d)^{1/\max_j w_j}.
\]
Since $1-z^\alpha\ge\min(1,\alpha)(1-z)$ on $[0,1]$ for $\alpha>0$, this implies $s\ge h(1-h/d)/B$. In a hypergraph $\rho=\binom hr/\binom kr\le(h/d)^2$ for $r\ge2$. In either case
\begin{equation}\label{seq:5}
 s\ge g/(2B),\qquad d\rho(1-\rho)\le g+s .
\end{equation}
The second inequality uses both $d\rho\le h$ and $d(1-\rho)=d-h+s$.

Let $J_E$ be the number of placements of the intersection shape. The probability of its particular vector of label counts is at most $e^{2gW}/J_E$. To see this, sum over common subblocks of the given shape. Each candidate contains at most $e^{gW}$ of them, since $d(k')-h\le d-h$. Their individual appearances are uniform by symmetry. If $h\le d/2$, use $\log J_E\ge h(\ell_n-W)$. Otherwise use $\log J_k-\log J_E\le(d-h)\ell_n$, by adding labels one at a time. Thus
\[
 \rho\log J_k-\log J_E\le -s\ell_n+(s+g)W.
\]

Truncation gives $Z_E\le c_E:=\sqrt\rho\,u+\sqrt{1-\rho}\,b_h$. Completing the square bounds the factor of $L_{iD}$ on $E$ by $e^{c_E^2/2}$. This removes the only coordinates the two likelihoods share. Under the null the remaining factor on $D\setminus E$ and $L_{jD'}$ are independent with mean one. Thus even for different shifts on $E$,
\[
 E_0 f_{iD} f_{jD'}\le e^{c_E^2/2},\qquad
 c_E^2/2\le\rho\log J_k+gW+T_0+2\sqrt{(g+s)\ell_n(gW+T_0)} .
\]
Including the probability of the count vector, the log contribution is at most
\[
 -s\ell_n+(s+4g)W+T_0+2\sqrt{(g+s)\ell_n(gW+T_0)} .
\]
Since $\ell_M=\log(eM)\ge1$, (37) gives $B^2=o(\ell_n)$ even for unequal dimensions. Thus $B/\sqrt{\ell_n}=o(1)$ and $\ell_n/B\to\infty$. In particular,
\[
 z:=\frac{B^2(W+T_0)}{\ell_n}
 =(r+4)\frac{B^2 W}{\ell_n}+4\frac{B^2\ell_M}{\ell_n}+\frac B{\sqrt{\ell_n}}
 \le \frac1{1000}+o(1)\le\frac1{400}
\]
eventually. By (\ref{seq:5}), the positive terms divided by $s\ell_n$ are at most $11z+2\sqrt{6z}<1/2$. Summing over count vectors, each candidate pair contributes at most
\begin{equation}\label{seq:6}
 \epsilon_n=(K+1)^r e^{-\ell_n/(4B)}=o(M^{-2})
\end{equation}
from distinct overlapping supports, since $rW+2\ell_M\le(r c_r+o(1))\ell_n/B^2$.

\subsection{Identical supports and the sum of errors}\label{supp:5.5}
Put $v_i'=J_{k_i}^{-1} E_0 f_{iD}^2$, independent of the particular placement. With $a=\alpha_i$ and $u=u_{k_i}$,
\[
 v_i'\le\bar\Phi_{\rm N}(u)e^{a^2}\Phi_{\rm N}(u-2a).
\]
If $a< u/2$ this is at most $e^{-u^2/4}$. For $u/2\le a<3u/4$, completing the exponent gives at most $e^{-(u-a)^2}\le e^{-u^2/16}$. For $a\ge3u/4$, using both Mills factors gives at most $C u^{-2}e^{-(u-a)^2}$. As $u\gtrsim\sqrt{\ell_n}$ and $\log M=o(\ell_n)$,
\[
 \sum_i\sqrt{v_i'}\le o(1)+\frac{C}{\sqrt{\ell_n}}\sum_i\varphi(u_{k_i}-\alpha_i)=o(1)
\]
whenever $\prod_i p_i\ge\delta>0$, by \ref{supp:5.2}. Keeping both Mills factors permits the full subpolynomial count range for bounded $B$.

Truncated likelihoods on disjoint supports are independent, so $\operatorname{Var}_0 V_i\le v_i'+\epsilon_n$. The bias bound in \ref{supp:5.3} and $M\sqrt{\epsilon_n}=o(1)$ now give the first part of (40). To bound the second sum in (40), it remains to count identical supports. These require equal shapes and contribute at most $\sqrt{v_i'v_j'}$ by Cauchy--Schwarz including the coincidence probability. Summing gives the second bound, $M^2\epsilon_n+(\sum_i\sqrt{v_i'})^2=o(1)$.

\section{Why arbitrary polynomial counts do not work}\label{supp:6}

Consider positive singletons in an $n\times n$ array with $N=n^2$. For $0<\beta\le1/64$ take $m=\lfloor N^\beta\rfloor$, $u=\bar\Phi_{\rm N}^{-1}(1/N)$ and $b=\bar\Phi_{\rm N}^{-1}(1/m)$. Put $t=\sqrt\beta$, fix a small $\lambda>0$, and let
\[
 a=u-b+(\log\lambda)/b .
\]
At multiplier one, (39) predicts $e^{-\lambda}$. We will bound the total variation distance from the null and compare its first-order growth near $\lambda=0$ with that of $1-e^{-\lambda}$. For related sparse mixture experiments see Ditzhaus and Janssen~\cite{DJ}.

Choose $m$ distinct coordinates uniformly and shift each by $a$. Denote the mixture by $Q$. Modify this experiment by independently conditioning each planted observation to lie below $T=u+c/u$, where $c=\log 16$, and let $\widetilde Q$ be the modified mixture. Put $p=\Phi_{\rm N}(T-a)$. Then $\TV(Q,\widetilde Q)\le1-p^m$. The normalized one-coordinate likelihood has second moment
\[
 D=p^{-2}e^{a^2}\Phi_{\rm N}(T-2a)\ge1 .
\]
For two independent supports the intersection $H$ is hypergeometric, and
\[
 1+\chi^2(\widetilde Q,P_0)=E D^H\le
       \exp\{(m^2/N)(D-1)\}
\]
by expanding in $D-1$ and using $(m)_j/(N)_j\le(m/N)^j$.

Mills' ratio gives $b/u\to t$, $m(1-p)\to\lambda e^{-tc}$ and
\[
 \frac{m^2}{N}e^{a^2}\Phi_{\rm N}(T-2a)
   \longrightarrow \lambda^2\frac{t^2}{1-2t}e^{c(1-2t)} .
\]
Indeed $z=2a-T\sim(1-2t)u$ and $a^2-z^2/2=u^2/2-b^2+2\log\lambda+c(1-2t)+o(1)$. Substitution of $\bar\Phi_{\rm N}(b)=1/m$ and $\bar\Phi_{\rm N}(u)=1/N$ yields the prefactor. Thus
\[
 \limsup_N\TV(Q,P_0)
 \le 1-e^{-\lambda e^{-tc}}+
 \frac12\sqrt{\exp\!\left\{\lambda^2\frac{t^2e^{c(1-2t)}}{1-2t}\right\}-1}.
\]
The upper bound on total variation and $1-e^{-\lambda}$ both vanish at zero. The right derivative of the bound there is
$16^{-t}(1+2t/\sqrt{1-2t})<1$ since $2/\sqrt{1-2t}\le4/\sqrt3<\log16$. The last bound is therefore strictly less than $1-e^{-\lambda}$ for sufficiently small fixed $\lambda>0$ depending on $\beta$. The risk is at least $1-\TV(Q,P_0)$. For any proposed envelope $n^\alpha$, $\alpha>0$, choose $0<\beta<\min\{1/64,\alpha/2\}$. Thus (39) fails uniformly even with $K=1$.